\documentclass[11pt,leqno]{amsart}

\usepackage{amsmath,amsthm}
\usepackage{latexsym}	
\usepackage{amssymb}
\usepackage{mathtools}
\usepackage[parfill]{parskip}
\usepackage{mathrsfs}
\usepackage{enumerate}
\usepackage{booktabs} 
\usepackage{hyperref} 
\usepackage{xcolor} 

\newtheorem{theorem}{Theorem}

\newtheorem{corollary}[theorem]{Corollary}

\newtheorem{lemma}[theorem]{Lemma}
\newtheorem*{claim*}{Claim}
\newtheorem{proposition}[theorem]{Proposition}

\theoremstyle{definition}
\newtheorem{definition}[theorem]{Definition}

\newtheorem{remark}[theorem]{Remark}

\numberwithin{theorem}{section}

\begin{document}

\bibliographystyle{plain}

\title{Lifting design curves}
\author {Ayodeji Lindblad}
\address{Department of Mathematics, Massachusetts Institute of Technology, Cambridge, Massachusetts 02139}
\email{ayodeji@mit.edu}
\maketitle

\begin{abstract}
We develop a broad, efficient set of constructions which ``lift'' design curves on the quotient of any manifold by any smooth isometric torus action to design curves on the original manifold. This gives an assortment of specific constructions: one builds a spherical $t$-design curve on $S^{2n+1}$ from a complex projective $\lfloor t/2\rfloor$-design curve on $\Bbb{CP}^n$, one builds a $t$-design curve on $\Bbb{CP}^n$ from a simplex $t$-design curve on $\Delta^n$, one builds a $t$-design curve on $S^n$ from a $t$-design curve on $B^{n-1}$, and so on. As one application, we inductively combine these constructions with separate ``stitching'' constructions and known results about $t$-design sets to prove that on any sphere, real projective space, or complex projective space $M$, for any $t\in\Bbb N_+$ and $L\geq\mathscr C_M t^{\lfloor d/2\rfloor(\lfloor d/2\rfloor-1)+d-1}$ ($\mathscr C_M$ a constant), there exists a $t$-design curve on $M$ of length $L$. This existence result (and, more generally, the stronger result that there exist asymptotically optimal sequences of $t$-design curves on all closed, connected Riemannian manifolds) also follows from recently released work of Ehler using different methods.
\end{abstract}

\section{Introduction}
\label{sec:intro}

We say a continuous, piecewise smooth, closed curve $\gamma:[0,1]\to S^d$ on the sphere is a \emph{spherical $t$-design curve} if
\begin{equation}\label{eq:designcurve}
\frac1{\ell(\gamma)}\int_0^1f(\gamma(s))|\gamma'(s)|\,ds=\int_{S^d}f\,d\sigma
\end{equation}
for all polynomials $f\in P_t(S^d)$ on the sphere of degree at most $t$, where $\ell(\gamma)$ is the length of $\gamma$ and $\sigma$ is the standard unit-normalized measure on $S^d$. Spherical $t$-design curves were introduced by Ehler and Gr\"ochenig \cite{EhlerGrochenig23} in analogy with spherical $t$-design sets $X\subset S^d$, which are finite subsets of the sphere such that 
\begin{equation*}\label{eq:design}
\frac1{|X|}\sum_{x\in X}f(x)=\int_{S^d}f\,d\sigma
\end{equation*}
for all $f\in P_t(S^d)$. Delsarte, Goethals, and Seidel introduced spherical $t$-design sets and provided a lower bound of asymptotic order $t^d$ as $t\to\infty$ on the smallest size $N_{d,t}$ of a spherical $t$-design set on $S^d$ \cite{Delsarte...77}. Spherical $t$-designs have attracted substantial interest in the past decades \cite{Bajnok92,Bannai79,BannaiBannai09,Bondarenko...13,CohnKumar07,HardinSloane02,Hong82,SeymourZalavsky84}. Major areas of interest have included constructions of small $t$-design sets \cite{BannaiBannai09,Cohn...06,CohnKumar07,HardinSloane02}, as well as the study of the asymptotic order of $N_{d,t}$ as $t\to\infty$. Subsequently smaller and smaller upper bounds were established on this order over decades \cite{Bajnok92,BondarenkoViazovska10,KorevaarMeyers93,Wagner91} until Bondarenko, Radchenko, and Viazovska showed that the lower bounds of Delsarte, Goethals, and Seidel are asymptotically optimal, proving that $N_{d,t}$ has asymptotic order $t^d$ as $t\to\infty$ \cite{Bondarenko...13}. This result was extended to analogous notions of $t$-design sets on more general manifolds by Etayo, Marzo, and Ortega-Cerd\`a \cite{Etayo...18}, and by Gariboldi and Gigante \cite{GariboldiGigante21}.

Motivated by the need for explicit constructions of short $t$-design curves and by applications to the asymptotics of such curves, the present work develops a broad, efficient construction (which we call our ``lifting'' construction and formalize as Theorem \ref{thm:constthm}) of design curves on a manifold $M$ from design curves on the quotient $N$ of this manifold by a smooth isometric torus action (where design curves on manifolds are defined as in Section \ref{sec:def}; this definition is generally analogous to \eqref{eq:designcurve}). Instances of this construction build a $t$-design curve on $S^{2n+1}$ from a $\lfloor t/2\rfloor$-design curve on the complex projective space $\Bbb{CP}^n$ (Theorem \ref{thm:cpntheorem}), a $t$-design curve on $\Bbb{CP}^n$ from one on the simplex $\Delta^n$ (Theorem \ref{thm:simplextheorem}), a $t$-design curve on $S^n$ from a $t$-design curve on $B^{n-1}$, and design curves on further manifolds from those on other spaces of interest; we discuss these constructions in detail in Section \ref{sec:specific}. 
It is known that the length of the smallest $t$-design curve on a manifold $M$ of dimension $d$ has asymptotic order at least $t^{d-1}$ \cite[Section 1]{EhlerGrochenig23}; sequences $(\gamma_t)_{t=1}^\infty$ of $t$-design curves achieving this asymptotic bound are called \emph{asymptotically optimal}. We note that our constructions relating $t$-design curves on such manifolds are all asymptotically optimally efficient, in that they take asymptotically optimal sequences of design curves on $N$ to asymptotically optimal sequences on $M$. Our constructions are also capable of producing $t$-design curves on spheres and other spaces which are known \cite{Ehler26c,KingMixon,Lindblad24} and conjectured \cite{KingMixon,Lindblad24} to be absolutely optimally short. 

The extraction of asymptotic results from these concrete constructions serves as an extension of past work in the study of $t$-design curves. Ehler and Gr\"ochenig observed \cite[Theorem 1.1]{EhlerGrochenig23} that the smallest length $\mathscr N_{d,t}$ of a spherical $t$-design curve on $S^d$ has asymptotic order at least $t^{d-1}$ as $t\to\infty$
. These authors showed that $\mathscr N_{2,t}$ has asymptotic order $t$ in that work \cite[Theorem 1.2]{EhlerGrochenig23}, and the present author combined this result with a novel geometric construction which produces $t$-design curves on $S^3$ from $\lfloor t/2\rfloor$-design curves on $S^2$ to show that $\mathscr N_{3,t}$ has asymptotic order $t^2$ as $t\to\infty$. In higher dimensions, Ehler and Gr\"ochenig proved that $\mathscr N_{d,t}$ has asymptotic order at most $t^{d(d-1)/2}$ as $t\to\infty$ \cite[Theorem 1.3]{EhlerGrochenig23}. Generalizing a construction which Ehler and Gr\"ochenig used to prove this result, we formalize a ``stitching'' construction that produces $t$-design curves on 2-point homogeneous spaces (so, spheres and projective spaces \cite{Wang52}) from $t$-design sets on these spaces and design curves on spheres. We then inductively combine this construction with known asymptotic results about $t$-design sets on 2-point homogeneous spaces \cite{Breger...18,Etayo...18} and with our ``lifting'' construction to prove Theorem \ref{thm:maintheorem}:

\begin{theorem}\label{thm:maintheorem}
For any compact, connected two-point homogeneous space $M$ of real dimension $d\in\{2,3,\dots\}$, there exists a constant $\mathscr C_M$ such that for $t\in\Bbb N_+$ and $L\geq\mathscr C_M t^{\lfloor d/2\rfloor(\lfloor d/2\rfloor-1)+d-1}$, there exists a $t$-design curve on $M$ (which will be unweighted when $M$ is a sphere, real projective space, or complex projective space, and weighted with weight function bounded away from 0 and $\infty$ otherwise) of length $L$ with finitely many self-intersections. When $d$ is odd, this curve will be simple.
\end{theorem}

Until recently, the aforementioned progression constituted the extent of direct progress known to the author towards the goal of proving existence of asymptotically shorter and shorter sequences $\{\gamma_t\}_{t=1}^\infty$ of spherical $t$-design curves. In the final stages of preparation of this work, a powerful new manuscript \cite{Ehler26b} of Ehler was released which made exceptional progress towards this goal. The existence result communicated by Theorem \ref{thm:maintheorem} and more now follow from that manuscript, which proved that there exist asymptotically optimal sequences of $t$-design curves on all closed, connected Riemannian manifolds of dimension at least 2. That work succeeds in adapting the strategy employed by Bondarenko, Radchenko, and Viazovska \cite{Bondarenko...13} and further authors \cite{Etayo...18,GariboldiGigante21}, who applied Brouwer degree theory to prove the corresponding result on spheres, and then more broadly on manifolds. 

Our proof of Theorem \ref{thm:maintheorem} differs fundamentally from that of Ehler, centering on our novel concrete geometric constructions of $t$-design curves alongside known asymptotic results concerning sequences of $t$-design sets on 2-point homogeneous spaces \cite{Etayo...18,Breger...18}. As mentioned above, these concrete constructions have applications to the construction of $t$-design curves of absolutely (rather than asymptotically) short length, in addition to applications to asymptotics. For example, note that the construction of $t$-design curves on $S^3$ from $\lfloor t/2\rfloor$-design curves on $S^2$ which was developed in work \cite{Lindblad24} of the present author to prove existence of asymptotically optimal $t$-design curves on $S^3$ arises as one member of an infinite family (Theorem \ref{thm:cpntheorem}) we now formalize. In that work, certain examples of short 2- and 3-design curves on $S^3$ arising from the construction were presented \cite[(23)]{Lindblad24}. Later work \cite{KingMixon} of King and Mixon observed that this 2-design curve is optimally short among all such curves \cite[Example 6]{KingMixon} (the first such result of its form concerning any $t$-design curve for $t>1$), and conjectured the same for the 3-design curve \cite[Conjecture 17]{KingMixon}. This result and conjecture were also observed for generalizations of these 2- and 3-design curves on $S^{2n+1}$ for all $n$. In fact, the production of all of these 3-design curves is fundamentally baked into our constructions: they arise naturally by applying one of our constructions (which arises from combining Theorems \ref{thm:cpntheorem} and \ref{thm:simplextheorem}) to the ``constant $1$-design curve'' which maps simply to the center point of the standard simplex $\Delta^n$. This is similarly true for the asymptotically optimal sequence of $t$-design curves on the torus $T^{n}$ which past work \cite[Section 3]{Lindblad24} of the author realized as a hint towards the applications of the general construction we now formalize, which arises naturally from applying our construction to the trivial $t$-design curve on $S^1$. In fact, these $t$-design curves have also now been shown to be optimally small among all $t$-design curves on $T^{n}$ by Ehler \cite{Ehler26c}. Further evidence that the constructions we develop will be able to produce optimally small or short $t$-design curves comes from the fact that related constructions in the setting of $t$-design sets have been effective in this realm \cite{Cohn...06,Kuperberg06,Lindblad23}. 

Theorem \ref{thm:constthm} in Section \ref{sec:specific} communicates our general ``lifting'' construction, which produces a weighted design curve with prescribed speed on a smooth Riemannian manifold from a weighted design curve on the quotient of this manifold by a smooth isometric torus action (where we note weighted design curves are defined in analogy with \eqref{eq:designcurve}, but where the left-hand integrand contains some weight function \cite{Lindblad25}). The weight function of the produced curve depends on this prescribed speed, allowing us to guarantee that the produced curve will be an unweighted $t$-design curve, even when the curve it is produced from is not. We now present Theorems \ref{thm:cpntheorem}, \ref{thm:simplextheorem}, and \ref{thm:balls}, which give examples of notable instances of our general construction. The first---which is the instance central to our proof of Theorem \ref{thm:maintheorem}---builds $t$-design curves on spheres from $\lfloor t/2\rfloor$-design curves on the complex projective spaces $\Bbb{CP}^n$ (which are formally introduced in Subsection \ref{sub:2point}). 

\begin{theorem}[Lifting design curves from $\Bbb{CP}^n$ to $S^{2n+1}$]\label{thm:cpntheorem}
Consider $n\in\Bbb N_+$, $t\in\Bbb N$, and a weighted $\lfloor t/2\rfloor$-design curve $(\beta,w)$ on $\Bbb{CP}^n$ with weight function which is bounded below by a positive constant. For any constant $c>0$ such that the functions $v:=cw|\beta'|$ and $\widetilde v:=\sqrt{c^2w^2-1}|\beta'|$ are weakly piecewise smooth and satisfy
\[v\geq|\beta'|,\quad\int_0^1\widetilde v(s)\,ds\geq|\phi_\beta|\]
(for $|\phi_\beta|\in[0,\pi]$ as in \eqref{eq:Phialpha}), we may construct an (unweighted) $t$-design curve $\gamma_{\beta,w,c}$ on $S^{2n+1}$ of length $\ell(\gamma_{\beta,w,c})=(t+1)c$. When $\beta$ has finitely many self-intersections, the same will be true of $\gamma_{\beta,w,c}$, and $\gamma_{\beta,w,c+\varepsilon}$ will then be simple for all $\varepsilon>0$.
\end{theorem}

\begin{remark}\label{rmk:cpnunweighted}
When $\beta$ is an unweighted $\lfloor t/2\rfloor$-design curve (so, when $w$ is the constant function $1/\ell(\beta)$), we can pick 
\[c:=\sqrt{\ell(\beta)^2+|\phi_\beta|^2},\] giving us
\[\ell(\gamma_{\beta,w,c})=(t+1)\sqrt{\ell(\beta)^2+|\phi_\beta|^2}.\]
\end{remark}

Theorem \ref{thm:RPcpntheorem} in Subsection \ref{sub:cpnactual} describes an analogous construction to that of Theorem \ref{thm:cpntheorem} which produces a $t$-design curve on $\Bbb{RP}^{2n+1}$ (or on other related spaces) rather than $S^{2n+1}$.

Theorem \ref{thm:simplextheorem} describes a construction which builds $t$-design curves on $\Bbb{CP}^n$ from those on the standard $n$-simplex $\Delta^n$ in $\Bbb R^{n+1}$ (which we equip with its Euclidean metric, and on which we define polynomials the restrictions of Euclidean polynomials):

\begin{theorem}[Lifting design curves from $\Delta^n$ to $\Bbb{CP}^n$]\label{thm:simplextheorem}
Consider $n\in\Bbb N_+$, $t\in\Bbb N$, and a weighted $t$-design curve $(\alpha,w)$ on $\Delta^n$ with weight function which is bounded below by a positive constant. We write $\sqrt\alpha:=(\sqrt{\alpha_1},\dots,\sqrt{\alpha_{n+1}})$.
For any constant $c>0$ such that the functions
\[v:=cw|{\alpha}'|,\quad\widetilde v:=\sqrt{v^2-|(\sqrt\alpha)'|^2}\]
are weakly piecewise smooth and satisfy
\[v\geq|(\sqrt\alpha)'|,\quad\int_0^1\widetilde v(s)\,ds\geq\frac{\pi}{t+1},\]
we may construct an (unweighted) $t$-design curve $\beta_{\alpha,w,c}$ on $\Bbb{CP}^n$ of length $\ell(\beta_{\alpha,w,c})=(t+1)^nc$. When $\alpha$ has finitely many self-intersections, $\beta_{\alpha,w,c}$ will have finitely many self-intersections. When additionally some coordinate $\alpha_j$ of $\alpha$ never evaluates to 0 or 1, $\beta_{\alpha,w,c+\varepsilon}$ will then be simple for all $\varepsilon>0$.
\end{theorem}

Theorem \ref{thm:balls} then describes a construction which builds $t$-design curves on $S^n$ from $t$-design curves on the unit ball $B^{n-1}$:

\begin{theorem}[Lifting design curves from $B^{n-1}$ to $S^{n}$]\label{thm:balls}
Consider $n\in\Bbb N_+$, $t\in\Bbb N$, and a weighted $t$-design curve $(\beta,w)$ on $B^{n-1}$ with weight function which is bounded below by a positive constant. We write $\beta_+:=(\beta,\sqrt{1-|\beta|^2})$. For any constant $c>0$ such that the functions
\[v:=cw|\beta'|,\quad \widetilde v:=\sqrt{v^2-|\beta'_+|^2}\]
are weakly piecewise smooth and satisfy
\[v\geq|\beta'_+|,\quad \int_0^1\widetilde v(s)\,ds\geq\frac{2\pi}{t+1},\]
we may construct an (unweighted) $t$-design curve $\gamma_{\beta,w,c}$ on $S^{n}$ of length $\ell(\gamma_{\beta,w,c})=(t+1)c$. When $\beta$ has finitely many self-intersections, $\gamma_{\beta,w,c}$ will have finitely many self-intersections. When additionally $\beta$ lies in the interior of $B^{n-1}$, $\gamma_{\beta,w,c+\varepsilon}$ will then be simple for all $\varepsilon>0$.
\end{theorem}

We introduce necessary background in Section \ref{sec:def}. We then present our general ``lifting'' construction (as Theorem \ref{thm:constthm}) and discuss numerous instances and applications of this construction in Section \ref{sec:specific}. We prove this general construction in Section \ref{sec:general}. We then verify the aforementioned ``stitching'' construction which produces $t$-design curves on two-point homogeneous spaces in Section \ref{sec:proj}, and combine these ``lifting'' and ``stitching'' constructions with known asymptotic results concerning $t$-design sets on two-point homogeneous spaces to provide a proof of Theorem \ref{thm:maintheorem} in Section \ref{sec:asymp}.

\section{Preliminaries}
\label{sec:def}

In this section, we present definitions used throughout this manuscript. We first discuss torus actions on manifolds, alongside a notion of design curves on these manifolds (defined using eigenfunctions of the Laplace-Beltrami operator) and their quotients in Subsection \ref{sub:torus}. We then introduce two-point homogeneous spaces and discuss another notion of design curves on these spaces (defined using restrictions of Euclidean polynomials to these spaces, which we realize as submanifolds of Euclidean space) in Subsection \ref{sub:2point}.

\subsection{Torus actions}
\label{sub:torus}

Consider a smooth compact connected Riemannian manifold $(M,\langle,\rangle)$ alongside the normalization $\mu$ of its Riemannian measure (so, $\mu(M)=1$) and its Laplace-Beltrami operator $\Delta=-\text{div}\circ\nabla$. Denoting by $H_{=l}(M)$ the $l$-eigenspace of $\Delta$ in $L^2(M,\mu)$, we write 
\begin{equation}\label{eq:HM}
H_\lambda(M):=\bigoplus_{l\in[0,\lambda]} H_{=l}(M),
\end{equation}
which is well-defined because  the spectrum of $\Delta$ is discrete. We call elements of $H_\lambda(M)$ \emph{diffusion polynomials on $M$}. Now, we say a curve $\gamma:[0,1]\to M$ is \emph{weakly piecewise smooth} if there exists a partition $0=s_0<\cdots<s_m=1$ such that $\gamma|_{(s_j,s_{j+1})}$ is smooth for each $j\in\{0,\dots,m-1\}$. 

\begin{definition}($H_\lambda$-design curves on manifolds)\label{def:Mdesign}
For a continuous, weakly piecewise smooth, rectifiable, closed curve $\gamma:[0,1]\to M$ and a function $w:[0,1]\to\Bbb R$, we say that $(\gamma,w)$ is a \emph{weighted $H_\lambda$-design curve} if 
\[\int_0^1f(\gamma(s))w(s)|\gamma'(s)|\,ds=\int_{M}f\,d\mu\]
for all $f\in H_\lambda(M)$.
\end{definition}

Considering a smooth isometric torus action 
\[{\operatorname{T}}:T^k\times M\to M\]
on $M$ (so $T^k:=\Bbb R^k/(2\pi\Bbb Z^k)$ is the $k$-dimensional torus for some $k\in\Bbb N_+$, which we equip with its flat Riemannian metric), we write $N:=M/{\operatorname{T}}$. We then consider the projection map $\Pi:M\to N$ alongside the pushforward $\nu:=\Pi_*\mu$ of the unit-normalization $\mu$ of the Riemannian measure on $M$ (which we note may differ from the Riemannian measure on $N_0$). $N$ will be a manifold when ${\operatorname{T}}$ is free, but will not otherwise. However, assuming for simplicity that the subset $M_0$ of $M$ on which ${\operatorname{T}}$ acts freely is nonempty and writing $N_0:=M_0/{\operatorname{T}}$, $N_0$ will then be a smooth manifold (which we equip with the quotient metric $\langle,\rangle_{N_0}$), and ${\operatorname{T}}$ will be the action of a principal $T^k$-bundle $T^k\to M_0\to N_0$. $M_0$ and $N_0$ will then be dense in $M$ and $N$ respectively by the principal orbit theorem
. We use density of $N_0$ in $N$ to define a weighted laplacian ${L}_N$ on $N$ by first specifying its action on smooth functions restricted to $N_0$. To this end, considering the function $V:N\to(0,\infty)$ taking a point $q\in N$ to the volume of $\Pi^{-1}(q)$, we have 
\[d\nu|_{N_0}=\frac{V}{\text{vol}(M)}\, d\text{\text{vol}}_{N_0},\]
where $d\text{\text{vol}}_{N_0}$ is the Riemannian volume measure on $N_0$ associated to $\langle,\rangle_{N_0}$. We note that $V$ will then be constant when all orbits of ${\operatorname{T}}|_{T^k\times M_0}$ are minimal by the first variation formula for volume
. For $\text{div}_{N_0}$ and $\nabla_{N_0}$ the divergence and gradient on $N_0$ arising from $\langle,\rangle_{N_0}$ respectively, we then define
\[{L}_Ng:=-\frac1V\text{div}_{N_0}(V\nabla_{N_0}(g|_{N_0}))\]
for 
\[g\in C^\infty(N):=\{h\in C(N)\:|\:\Pi^*h\in C^\infty(M)\},\]
($C(N)$ the continuous functions on $N$ and $C^\infty(M)$ the smooth functions on $M$) and extend to $L^2(N,\nu)$ by taking the self-adjoint closure. We can then directly see that, denoting by $\Delta_N$ the self-adjoint closure (acting on $L^2(N,\nu)$) of the Laplace-Beltrami operator on $N_0$, if the orbits of ${\operatorname{T}}|_{T^k\times M_0}$ are minimal, we will have 
\begin{equation*}
{L}_N=\Delta_N.
\end{equation*}
Moreover, it will always be the case that 
\begin{equation}\label{eq:altdef}
({L}_Ng)\circ\Pi=\Delta(g\circ\Pi)
\end{equation}
for any $g\in L^2(N,\nu)$
.
We then denote by $H_{=l}(N)$ the $l$-eigenspace of ${L}_N$ in $L^2(N,\nu)$ and write
\begin{equation*}\label{eq:HN}
H_\lambda(N):=\bigoplus_{l\in[0,t]} H_{=l}(N),
\end{equation*}
which is well-defined by construction. We call elements of $H_\lambda(N)$ \emph{diffusion polynomials on $N$ associated to ${L}_N$}.
We then say a curve $\alpha:[0,1]\to N$ is \emph{weakly piecewise smooth} if there exists a partition $0=s_0<\cdots<s_m=1$ such that $\gamma|_{(s_j,s_{j+1})}$ has image contained in $N_0$ and is smooth as a map $\gamma|_{(s_j,s_{j+1})}:(s_j,s_{j+1})\to N_{0}$ for each $j\in\{0,\dots,m-1\}$. 

\begin{definition}[$H_\lambda$-design curves on quotients]\label{def:Ndesign}
For a continuous, weakly piecewise smooth, rectifiable, closed curve $\alpha:[0,1]\to N$ and a function $w:[0,1]\to\Bbb R$, we say that $(\alpha,w)$ is a \emph{weighted $H_\lambda$-design curve} if
\[\int_0^1g(\alpha(s))w(s)|\alpha'(s)|\,ds=\int_{N}f\,d\nu\]
for all $g\in H_\lambda(N)$.
\end{definition}

We now conclude this subsection by highlighting spaces of polynomials on the torus $T^k$ itself. We have already defined $H_\lambda(T^k)$, which completeness of the Fourier basis $\{e^{im\cdot\theta}\}_{m\in\Bbb Z^k}$ of $L^2(T^k)$ and the identity
\[\Delta_{T^k}e^{im\cdot\theta}=|m|^2e^{im\cdot\theta}\]
show will satisfy
\[H_{\lambda}(T^k)=\{e^{im\cdot\theta}\:|\:|m|\leq \sqrt{\lambda}\}.\]
Defining
\begin{equation*}\label{eq:Pinfty}
P_t(T^k):=\left\{e^{im\cdot\theta}\:\middle|\:\sup_{j\in\{1,\dots,k\}}|m_j|\leq t\right\},
\end{equation*}
we then have 
\begin{equation}\label{eq:polyinclusion}
H_{\lambda}(T^k)\subset P_{\lfloor\sqrt\lambda\rfloor}(T^k)
\end{equation}
for all $\lambda\in[0,\infty)$. We then say that a finite subset $X\subset T^k$ is a \emph{$t$-design set} if 
\[\frac1{|X|}\sum_{x\in X}f(x)=\int_{T^k}f\,d\sigma\]
for all $f\in P_t(T^k)$.
We make use of such $t$-design sets and the inclusion \eqref{eq:polyinclusion} in our general ``lifting'' construction (Theorem \ref{thm:constthm}) which uses the torus action $\operatorname T$ to build weighted $t$-design curves on $M$ from those on $N$.

We discuss notable examples of torus actions on Riemannian manifolds in Section \ref{sec:specific}. Important families of examples arise on certain two-point homogeneous spaces, which we formally introduce in Subsection \ref{sub:2point}.

\subsection{Two-point homogeneous spaces}
\label{sub:2point}

A Riemannian manifold $(M,\langle,\rangle)$ with Riemannian distance function $d_M:M^2\to\Bbb R$ is called a \emph{two-point homogeneous space} if, for any $(p,p'),(q,q')\in M^2$ such that $d_M(p,p')=d_M(q,q')$, there exists an isometry $\phi$ of $(M,g_M)$ such that $\phi(p)=q$ and $\phi(p')=q'$. 
The principal example of a two-point homogeneous space is the unit sphere $S^n$ in $\Bbb R^{n+1}$, which we equip with its standard Riemannian metric
\[\langle v,w\rangle_{S^n}:=\langle v,w\rangle_\Bbb R\quad(T_p S^n=\{v\in\Bbb R^{n+1}\:|\:\langle p,v\rangle_\Bbb R=0\})\]
alongside its associated Riemannian distance function
\begin{equation}\label{eq:spheremetric}
d_{S^n}(p,q)=\arccos\langle p,q\rangle_\Bbb R
\end{equation}
The remaining two-point homogeneous spaces are then exactly the real, complex, quaternionic, and octonionic projective spaces \cite{Wang52}. We now present a unified construction of all such spaces. To this end, we consider the real numbers $\Bbb R$, the complex numbers $\Bbb C$, the quaternions $\Bbb H$, and the octonions $\Bbb O$, which Hurwitz's theorem \cite[Section 10]{Ebbinghaus...91} states are exactly the normed division algebras over the real numbers. These algebras are respectively generated over $\Bbb R$ by elements $\{1\}$, $\{i\}$, $\{i,j\}$, and $\{i,j,l\}$, where $i,j$, and $l$ pairwise anticommute and each square to $-1$. $\Bbb R$ and $\Bbb C$ are commutative and associative, while $\Bbb H$ is associative, but $\Bbb O$ is merely alternative, which a lemma \cite[Section 3]{Schafer66} of Artin states is equivalent to the subalgebra generated by any two octonions being associative. As real vector spaces, $\Bbb R$, $\Bbb C$, $\Bbb H$, and $\Bbb O$ then have dimensions 1, 2, 4, and 8. For an element $a$ of one of these spaces, we denote by $\Re(a)$ the real part of $a$ and consider the complex conjugation operation $\overline a:=2\Re(a)-a$. For any matrix $A$ with entries in one of these spaces, we denote by $A^t$ the transpose of $A$, and by $A^*:=(\overline A)^t$ the conjugate transpose of $A$.

We first consider the \emph{spin factors}
\[\mathscr S_{n+1}:=\left\{\begin{bmatrix}
a & c^t \\ c & b
\end{bmatrix}\:\middle|\:a,b\in\Bbb R,\:c\in\Bbb R^n\right\}\]
for each $n\in\Bbb N_+$. These are isomorphic to $\Bbb R\oplus\Bbb R^n\oplus\Bbb R$ as vector spaces, but we equip each with the multiplication
\[\begin{bmatrix}
a & c^t \\ c & b
\end{bmatrix}\circ\begin{bmatrix}
\alpha & \gamma^t \\ \gamma & \beta
\end{bmatrix}=\begin{bmatrix}
a\alpha+\langle c,\gamma\rangle_\Bbb R & \frac12((a+b)\gamma+(\alpha+\beta)c)^t \\ \frac12((a+b)\gamma+(\alpha+\beta)c) & b\beta+\langle c,\gamma\rangle_\Bbb R
\end{bmatrix}.\]
We then consider the \emph{$\Bbb A$-hermitian matrix algebras}
\begin{equation}\label{eq:Keq}
\begin{gathered}
\mathscr H_{n+1}(\Bbb A):=\{A\in\Bbb A^{(n+1)^2}\:|\:A^*=A\} \\
\text{for}\quad \Bbb A\in\{\Bbb R,\Bbb C,\Bbb H,\Bbb O\},\quad n\in\Bbb N_+\quad(n\in\{1,2\}\text{ if }\Bbb A=\Bbb O),
\end{gathered}
\end{equation}
which we equip with the multiplications 
\[A\circ B:=\frac12(AB+BA)\] 
and trace operations.
The spaces $\mathscr S_{n+1}$ and $\mathscr H_{n+1}(\Bbb A)$ are then exactly the finite-dimensional simple Euclidean Jordan algebras
. We equip each such Jordan algebra $\mathscr A$ with the inner product 
\[\langle A,B\rangle_{\mathscr A}:=\frac{1}{2\sigma_\mathscr A^2}\Re(\text{tr}(A\circ B)),\]
where $\sigma_{\mathscr A}$ is $1/2$ if $\mathscr A$ is a spin factor and 1 if $\mathscr A$ is an $\Bbb A$-hermitian matrix algebra, and where the trace $\text{tr}(A)$ of a formal array $A$ with diagonal entries in some $\Bbb A$ is defined to be the sum of those diagonal entries. We then consider the manifold 
\[M_\mathscr A:=\{p\in\mathscr A\:|\:p\circ p=p,\:\text{tr}(p)=1\}\]
of primitive idempotents of $\mathscr A$, which we equip with the Riemannian metric 
\[\langle v,w\rangle_{M_\mathscr A}:=\langle v,w\rangle_{\mathscr A}\quad\left(T_pM_\mathscr A=\{v\in\mathscr A\:|\:2p\circ v=v\}\right)\]
induced by the inner product on $\mathscr A$, so $M_{\mathscr A}$ has Riemannian distance function
\begin{equation}\label{eq:Mdistfunc}
d_{M_\mathscr A}(p,q)=\frac1{\sigma_\mathscr A}\arccos\sqrt{\Re(\text{tr}(p\circ q))}.
\end{equation}
These spaces are exactly the two-point homogeneous spaces, up to metric rescaling \cite{Wang52}. Now, we consider the $\Bbb A$-projective spaces 
\begin{equation}\label{eq:projspacedef}
\begin{gathered}
\Bbb{AP}^n:=\{[p]\:|\:p\in S^{(a+1)(n+1)-1}\},\quad
[p]:=\begin{cases}
\left\{\frac{(p\overline p_{n+1})\zeta}{|p_{n+1}|}\:\middle|\:p\in S^a\right\} & p_{n+1}\neq0 \\
\{p\zeta\:|\:\zeta\in S^a\} & p_{n+1}=0,
\end{cases}
\end{gathered}
\end{equation}
for $\Bbb A$ and $n$ as in \eqref{eq:Keq} ($\Bbb{AP}^n\neq\Bbb{OP}^2$) and $a:=\dim_\Bbb R\Bbb A-1$, which we equip with the quotient metrics descending from $S^{(a+1)(n+1)-1}$ via the \emph{$\Bbb A$-projective maps}
\[\Pi_\Bbb A:S^{(a+1)(n+1)-1}\to\Bbb{AP}^{n},\quad p\mapsto[p].\]
We then have isometries
\begin{gather*}\label{eq:sphereisom}
\varphi_{\mathscr S_{n+1}}:S^n\subset\Bbb R\oplus\Bbb R^n\to M_{\mathscr S_{n+1}},\quad (p_0,p)\mapsto\frac12\begin{bmatrix}
1+p_0 & p^t \\ p & 1-p_0
\end{bmatrix}, \\
\varphi_{\mathscr H_{n+1}(\Bbb A)}:\Bbb{AP}^n\to M_{\mathscr H_{n+1}(\Bbb A)},\quad [p]\mapsto pp^*.\label{eq:projisom}
\end{gather*}
We similarly refer to the manifold $\Bbb{OP}^2:=M_{\mathscr H_{3}(\Bbb O)}$ as the \emph{octonionic projective plane}. We refer the reader to the work of Baez \cite{Baez01} on the octonions for further reading on this and related spaces. 

Fixing a two-point homogeneous space $M_\mathscr A$ of dimension $d$, we may now realize $S^{d-1}$ as the total space of a certain bundle: the trivial $\Bbb R^0$-bundle with projection the identity when $\mathscr A$ is a spin factor ($\sigma_\mathscr A=1/2$), and the $S^a$-bundle with projection $\Pi_\Bbb A$ when $\mathscr A$ is an $\Bbb A$-hermitian matrix algebra ($\sigma_\mathscr A=1$). This gives an orthogonal decomposition 
\begin{equation}\label{eq:splitting}
TS^{d-1}\cong V_\mathscr A\oplus H_\mathscr A
\end{equation}
of the tangent bundle of the sphere $S^{d-1}$.
We can see because the map $\varphi_{\mathscr H_{n+1}(\Bbb A)}$ is an isometry that
\begin{equation}\label{eq:characterization}
|\text{proj}_{(H_\mathscr A)_\zeta}|^2=\begin{cases}
|v|^2 & \sigma_\mathscr A=1/2 \\
|v\zeta^*+\zeta v^*|^2 & \sigma_\mathscr A=1
\end{cases}.
\end{equation}
We will use the decomposition \eqref{eq:splitting} and the identity \eqref{eq:characterization} to understand the geometry of geodesic spheres in two-point homogeneous spaces during our construction of $t$-design curves on these spaces in Section \ref{sec:proj}.

We conclude by defining spaces of polynomials on the two-point homogeneous spaces, then defining $t$-design curves on these spaces. First, fixing one of the Jordan algebras $\mathscr A$ described above, we define $P_t(\mathscr A)$ to be the space of polynomials of degree at most $t$ on $\mathscr A$ (which, here, we think of as nothing more than its underlying Euclidean vector space). We then define 
\begin{equation*}\label{eq:polyrestrict}
P_t(M_\mathscr A):=\{f|_{M_\mathscr A}\:|\:f\in P_t(\mathscr A)\},\quad P_t(\varphi_{\mathscr A}^{-1}(M_\mathscr A)):=\varphi_A^*(P_t(M_\mathscr A))
\end{equation*}
to be the space of polynomials of degree at most $t$ on $M_{\mathscr A}$ and $\varphi_\mathscr A(M_{\mathscr A})$, where $\varphi_{\mathscr A}^*f:=f\circ\varphi_\mathscr A$ is the pullback of $f$ by $\varphi_\mathscr A$. We note that $P_t(S^n)$ then exactly coincides with the standard definition of this space as the restriction of polynomials of degree at most $t$ on $\Bbb R^{n+1}$ to $S^n$. 

With these polynomial spaces defined, we now consider a notion of weighted $t$-design curves on a compact connected two-point homogeneous space $M$ (which we equip with the unit-normalization $\mu$ of its Riemannian measure):

\begin{definition}[$t$-design curves on two-point homogeneous spaces]
For a continuous, weakly piecewise smooth, rectifiable, closed curve $\gamma:[0,1]\to M$ on $M$ and a function $w:[0,1]\to\Bbb R$, we say that $(\gamma,w)$ is a \emph{weighted $t$-design curve on $M$} if 
\[\int_0^1f(\gamma(s))w(s)|\gamma'(s)|\,ds=\int_M f\,d\mu\]
for all $f\in P_t(M)$.
\end{definition}

We also consider $t$-design sets on these spaces, which will be used in Section \ref{sec:proj} to build weighted $t$-design curves:

\begin{definition}[$t$-design sets on two-point homogeneous spaces]
For a finite subset $X\subset M$, we say that $X$ is a \emph{$t$-design set on $M$} if 
\[\frac1{|X|}\sum_{x\in X}f(x)=\int_M f\,d\mu\]
for all $f\in P_t(M)$.
\end{definition}

Subsections \ref{sub:torus} and \ref{sub:2point} have now presented two distinct definitions of $t$-design curves on two-point homogeneous spaces. 
Table \ref{tab:PH} describes the values of $\lambda$ such that $P_t(M)=H_\lambda(M)$ for each two-point homogeneous space $M$ and each $t\in\Bbb N$.

\begin{table}[h]
\centering
\caption{The values of $\lambda$ such that $P_t(M)=H_\lambda(M)$ for each two-point homogeneous space $M$ (whose metric is normalized as in Subsection \ref{sub:2point}) and each $t\in\Bbb N$, as in a table \cite[Table 2]{Anderson...23} of Anderson et al.} \label{tab:PH}
\begin{tabular*}{.45\textwidth}{@{\extracolsep{\fill}} *{2}{c}}
\toprule
$M$ & $\lambda$ \\ 
\midrule
$S^n$ & $t(t+n-1)$ \\  
$\Bbb{RP}^n$ & $2t(2t+n-1)$ \\
$\Bbb{CP}^n$ & $4t(t+n)$ \\  
$\Bbb{HP}^n$ & $4t(t+2n+1)$ \\
$\Bbb{OP}^n$ & $4t(t+4n+3)$ \\  
\bottomrule
\end{tabular*}
\end{table}

\section{Lifting design curves: constructions and applications}
\label{sec:specific}

This section is devoted to discussing notable instances and applications of the construction of Theorem \ref{thm:constthm}, which builds a weighted $H_\lambda$-design curve $(\gamma_{\alpha,v},w_{\alpha,v})$ with prescribed speed $|\gamma'_{\alpha,v}|$ on a manifold $M$ from a weighted $H_\lambda$-design curve $(\alpha,w)$ on the quotient $N$ of $M$ by a torus action. We begin by presenting the general theorem, which will be proved in Section \ref{sec:general}. To this end, as in Subsection \ref{sub:torus}, we consider a smooth isometric torus action ${\operatorname{T}}:T^k\times M\to M$ on a smooth compact connected Riemannian manifold $M$ and denote by $N:=M/{\operatorname{T}}$ the quotient of $M$ by this action. For $\lambda\geq0$, we denote by $t_\lambda$ the smallest element of $\Bbb N$ such that 
\begin{equation}\label{eq:polyinclusioncond}
\operatorname T_p^*(H_\lambda(M))\subset P_{t_\lambda}(T^k)\quad\text{for all}\quad p\in M.
\end{equation}
Lemma \ref{lem:toruslem} in Subsection \ref{sub:diffusion} and \eqref{eq:polyinclusion} show that $t_\lambda\leq\lfloor\Phi\sqrt\lambda\rfloor$, where we set
\begin{equation}\label{eq:bigLambda}
\Phi:=\max_{v\in T_0T^k,\,|v|=1}\Phi_v\quad\text{for}\quad \Phi_v:=\max_{p\in M}|(d{\operatorname{T}}_p)_0(v)|.
\end{equation}
$\Phi_v$ is then a constant which measures the maximum speed with which ${\operatorname{T}}_v$ can move a point of $M$, and $\Phi$ measures the maximum speed for all unit $v$. When $k=1$, we note that $2\pi\Phi$ will be exactly the supremum of the circumferences of orbits of ${\operatorname{T}}$. Then, for $\widetilde\alpha:[0,1]\to M$ a horizontal lift of a curve $\alpha:[0,1]\to N$ (as built, for example, in Lemma \ref{lem:HZ} in Subsection \ref{sub:liftsub}) and some $t\in\Bbb N_+$, we pick a generator $g_j$ of the cyclic group of order $(t+1)^k$ and set
\begin{equation}\label{eq:Phialpha}
\phi_\alpha:={\operatorname{T}}_{\phi_g}({\operatorname{T}}_{\widetilde\alpha(1)}^{-1}(\widetilde\alpha(0)))\quad\text{for}\quad\phi_g:=2\pi\left(\frac{g_1}{t+1},\dots,\frac{g_k}{(t+1)^k}\right).
\end{equation}
Finally, we note that for a curve $\gamma$ in a measure space, we say its \emph{covering radius} $\rho_\gamma$ is the radius of the largest open ball disjoint from its image.

Having fixed the necessary constants and notation, we are ready to present Theorem \ref{thm:constthm}:

\begin{theorem}[The general ``lifting'' construction]\label{thm:constthm}
Consider a smooth isometric torus action $\operatorname T:T^k\times M\to M$ on a smooth compact connected Riemannian manifold $M$ and set $N:=M/\operatorname T$. We fix a weighted $H_\lambda$-design curve $(\alpha,w)$ on $N$ for some $\lambda\geq0$. We then fix an $L^1$-integrable, weakly piecewise smooth function $v:[0,1]\to(0,\infty)$ such that 
$\widetilde v:=\sqrt{v^2-|\alpha'|^2}$ is 
real and
weakly piecewise smooth with integral
\begin{equation}\label{eq:vass}
\int_0^1\widetilde v(s)\,ds\geq \Phi_{\phi_\alpha},
\end{equation}
where $\phi_\alpha\in T^k$ is as in \eqref{eq:Phialpha} and $\Phi_{\phi_\alpha}$ is as in \eqref{eq:bigLambda}. 
For $t_\lambda\leq\lfloor\Phi\sqrt\lambda\rfloor$ as in \eqref{eq:polyinclusioncond} and any natural number $t\geq t_\lambda$, we write
\begin{equation}\label{eq:req}
w_{\alpha,v}:=\frac{w|\alpha'|}{(t+1)^kv}\circ r\quad\text{for}\quad r(s):=(t+1)^ks-\lfloor(t+1)^ks\rfloor.
\end{equation}
We may construct a weighted $H_\lambda$-design curve $(\gamma_{\alpha,v},w_{\alpha,v})$ on $M$ satisfying
\begin{equation}\label{eq:gencovradbound}
\Pi\circ\gamma_{\alpha,v}=\alpha\circ r,\quad|\gamma_{\alpha,v}'|=(t+1)^kv\circ r, \quad\rho_{\gamma_{\alpha,v}}\leq\sqrt{\rho_\alpha^2+\frac{\pi^2\Phi^2k}{(t+1)^2}}.
\end{equation}
When $\alpha$ has finitely many self-intersections, $\gamma_{\alpha,v}$ will as well. When we also have that \eqref{eq:vass} is a strict inequality, $v>|\alpha'|$, and the subgroup $\langle\phi_g\rangle\subset T^k$ as in \eqref{eq:Phialpha} acts freely on $\Pi^{-1}(\alpha([0,1]))$, $\gamma_{\alpha,v}$ will be simple.
\end{theorem}

\begin{remark}\label{rmk:unweighted}
Say $w$ is bounded below by a positive constant. For any constant $c>0$ such that the functions $v:=cw|\alpha'|$ and $\widetilde v:=\sqrt{c^2w^2-1}|\alpha'|$ are piecewise smooth and
\[v\geq|\alpha'|,\quad \int_0^1\widetilde v(s)\,ds\geq\Phi_{\phi_\alpha},\]
we may take such $v$ in Theorem \ref{thm:constthm}. Then, $w_{\alpha,v}$ will be constant, so $\gamma_{\alpha,v}$ will be an unweighted $H_\lambda$-design curve on $M$ of length
\[\int_0^1|\gamma'_{\alpha,v}(s)|\,ds=(t+1)^kc\int_0^1w(s)|\alpha'(s)|\,ds=(t+1)^kc.\]
\end{remark}

\begin{remark}
The arguments presented in the proof of Theorem \ref{thm:constthm} can be adapted to provide analogues of Theorem \ref{thm:constthm} which gives constructions that relate $t$-design sets (in which case analogues exist in certain cases \cite{Cohn...06,Koning98,Kuperberg06,Lindblad23,Okuda15}), hybrid $t$-designs \cite{Ehler26a}, the natural notion of $t$-design submanifolds (and mixed-dimension hybrids thereof), and further generalizations of $t$-designs \cite{Lindblad25}. We omit formalizations of such constructions for brevity and scope, but note that they are straightforward to produce from the techniques applied to prove Theorem \ref{thm:constthm}.
\end{remark}

The remainder of this section is devoted to discussion of specific constructions given by Theorem \ref{thm:constthm} and applications thereof. We first consider the construction of Theorem \ref{thm:cpntheorem} which builds a $t$-design curve on $S^{2n+1}$ from a weighted $\lfloor t/2\rfloor$-design curve on $\Bbb{CP}^n$ in Subsection \ref{sub:cpnactual}, then consider the construction of Theorem \ref{thm:simplextheorem} which builds a $t$-design curve on $\Bbb{CP}^n$ from a weighted $t$-design curve on $\Delta^n$ in Subsection \ref{sub:simplexactual}. We then present the construction of Theorem \ref{thm:balls} which builds a $t$-design curve on $S^n$ from a weighted $t$-design curve on $B^{n-1}$ in Subsection \ref{sub:tothedisk}. 
We then conclude by discussing the construction which builds design curves on tori (and products with tori) in Subsection \ref{sub:products}.

\subsection{From complex projective spaces to spheres}
\label{sub:cpnactual}

Fixing $n\in\Bbb N_+$, we consider the \emph{complex projective action} (also called the \emph{Hopf action})
\[{\operatorname{T}}_\Bbb C:T^1\times S^{2n+1}\to S^{2n+1},\quad (\theta,p)\mapsto e^{i\theta}p\]
on the sphere $S^{2n+1}$. The quotient of $S^{n+1}$ by this action is then exactly $\Bbb{CP}^n$, as defined in \eqref{eq:projspacedef}; we call the quotient map
\[\Pi_\Bbb C:S^{2n+1}\to\Bbb{CP}^n,\quad p\mapsto[p]\]
the \emph{complex projective map}. Theorem \ref{thm:cpntheorem} presents our general construction (Theorem \ref{thm:constthm}) in the setting where ${\operatorname T}$ is the complex projective action ${\operatorname T}_\Bbb C$, and where the produced curve $\gamma_{\beta,w}$ is taken to be an unweighted $t$-design curve. We first discuss applications of this construction, then verify that it follows from Theorem \ref{thm:constthm}, as desired.

Consider the isometry
\[h:\Bbb{CP}^1\to S^2,\quad[(a,b)]\mapsto(|a|^2-|b|^2,2a\overline b),\]
which we note satisfies $h^*(P_t(S^2))=P_t(\Bbb{CP}^1)$ for all $t\in\Bbb N$ \cite[Lemma 2.5]{Lindblad23}. The $n=1$ case of Theorem \ref{thm:cpntheorem} is therefore equivalent to a construction which builds $t$-design curves on $S^3$ from weighted $\lfloor t/2\rfloor$-design curves on $S^2$. This recovers the construction \cite[Theorem 1.3]{Lindblad24} which was used by the present author to prove existence of asymptotically optimal sequences of $t$-design curves on $S^3$. Generalizing this, Theorem \ref{thm:constthm} is essential to the proof of Theorem \ref{thm:maintheorem}, which we verify in Section \ref{sec:asymp} after developing further constructions central to the argument. 

The aforementioned prior work \cite{Lindblad24} of the author applied its central construction \cite[Theorem 1.3]{Lindblad24} to produce examples of $t$-design curves on $S^3$ for $t\in\{1,\dots,27\}$ \cite[Section 3]{Lindblad24}. Two such curves are the $t$-design curves
\[\gamma_t:[0,1]\to S^3\subset\Bbb C^2,\quad \frac1{\sqrt 2}(e^{2\pi is},e^{-2\pi its})\]
for $t\in\{2,3\}$, which arise from applying the construction of interest to the optimally short 1-design curve $\beta_t:t\mapsto(0,\cos(2\pi t),\sin(2\pi t))$ which traces out the equator on $S^2$ \cite[(23)]{Lindblad24}. More recent work \cite{KingMixon} of King and Mixon observed that these 2-design curves are optimally short among all 2-design curves on $S^{2n+1}$ \cite[Example 6]{KingMixon} (we note that, before this result and its generalization to higher dimensions \cite[Example 6]{KingMixon}, there was not a single $t$-design curve known to have optimally small length among such curves for $t>1$), and conjectured the same for the 3-design curve \cite[Conjecture 17]{KingMixon}. 

Generalizing the above construction of the curves $\gamma_t$ to higher dimensions, the $t$-design curves 
\begin{equation*}\label{eq:S2n+1tdesign}
\begin{gathered}
\gamma_{2n+1,t}:[0,1]\to S^{2n+1}\subset\Bbb C^{n+1}, \\
\frac1{\sqrt{n+1}}\left(e^{2\pi i(t+1)(n\pi+\phi)s},e^{2\pi i(t+1)((n-2)\pi+\phi)s},\dots,e^{2\pi i(-n\pi+\phi)s)s}\right) \\
\left(\phi:=\phi_{\beta_{n,t}}=\frac{2\pi}{t+1}-(n\bmod 2)\pi\right)
\end{gathered}
\end{equation*}
for $t\in\{2,3\}$ arise from applying Theorem \ref{thm:cpntheorem} to the 1-design curve
\begin{equation}\label{eq:cpn1design}
\beta_{n,t}:[0,1]\to\Bbb{CP}^n,\quad\left[\frac1{\sqrt{n+1}}(e^{2\pi ins},e^{2\pi i(n-1)s},\dots,1)\right]
\end{equation}
on $\Bbb{CP}^n$. Ehler, Gr\"ochenig, and Karner presented examples \cite[Example 2.2]{EhlerGrochenigKarner25} of $t$-design curves on $S^{2n+1}$ for $t\in\{2,3\}$ which bear some resemblance to these curves $\gamma_{2n+1,t}$. In addition their result on $S^3$, King and Mixon showed that the 2-design curves of Ehler, Gr\"ochenig, and Karner are optimally short among such curves \cite[Example 6]{KingMixon}, and conjectured the same for the 3-design curves \cite[Conjecture 17]{KingMixon}. We note that while the 2-design curves $\gamma_{2n+1,2}$ do not agree with the 2-design curves presented by Ehler, Gr\"ochenig, and Karner (and, in fact, are longer), the 3-design curves $\gamma_{2n+1,3}$ do recover the 3-design curves of interest in these works.

In fact, a richer geometric phenomenon underlies the construction of the $t$-design curves $\gamma_{2n+1,t}$: specifically, the 1-design curve $\beta_{n,t}$ as in \eqref{eq:cpn1design} exactly results from applying our Theorem \ref{thm:simplextheorem} to the ``constant $1$-design curve'' $\alpha:[0,1]\to\Delta^n$ which maps to the center of the simplex, and so the $\gamma_{2n+1,t}$ naturally arise from the composition of Theorems \ref{thm:simplextheorem} and \ref{thm:cpntheorem}. In this sense, the production of these $t$-design curves is fundamentally baked into the constructions we present. We discuss Theorem \ref{thm:simplextheorem} further in Subsection \ref{sub:simplexactual}.

We now formally realize Theorem \ref{thm:cpntheorem} as one case of Theorem \ref{thm:constthm}:

\begin{proof}[Proof of Theorem \ref{thm:cpntheorem}]
Fix any $t\in\Bbb N$. We may observe from Table \ref{tab:PH} that, setting $\lambda:=t(t+2n)$, we have 
\[H_\lambda(S^{2n+1})=P_t(S^{2n+1}),\quad H_\lambda(\Bbb{CP}^n)=P_{\lfloor t/2\rfloor}(\Bbb{CP}^n).\]
Then, because $(\operatorname T_\Bbb C)_p$ is isometry for all $p\in S^{2n+1}$, we certainly have 
\[(\operatorname T_\Bbb C)_p^*(H_\lambda(S^{2n+1})=(\operatorname T_\Bbb C)_p^*(P_t(S^{2n+1}))\subset P_t(T^1).\]
Therefore, our choice of $\lambda$ and $t$ is compatible with the notation of Theorem \ref{thm:constthm} with $M=S^{2n+1}$ and $\operatorname T=\operatorname T_\Bbb C$ (so, $N=\Bbb{CP}^n$). 
As noted after the definition \eqref{eq:bigLambda} of $\Phi$, when $k=1$, we will have $2\pi\Phi=2\pi$, and thus $\Phi_{\phi_\alpha}=\Phi=1$. Having made these choices and observations, applying Remark \ref{rmk:unweighted} to Theorem \ref{thm:constthm} exactly gives the statement of Theorem \ref{thm:cpntheorem}.
\end{proof}

We now present a mild generalization of Theorem \ref{thm:cpntheorem} which builds $t$-design curves on $\Bbb{RP}^{2n+1}$ and other related spaces. To this end, considering the subgroup $\langle2\pi/m\rangle$ of order $p$ of $T^1$ we consider the lens spaces
\[L_m^{2n+1}:=S^3/({\operatorname T_\Bbb C})|_{\langle2\pi/m\rangle\times S^3}.\]
We can observe that $L^{2n+1}_2=\Bbb{RP}^{2n+1}$. The complex projective action $\operatorname T_\Bbb C$ on $S^{2n+1}$ then descends to an action 
\[{\operatorname T}_{m,\Bbb C}:T^1\times S^{2n+1}\to S^{2n+1},\quad(\theta,p)\mapsto[e^{2\pi im\theta}p]\]
whose quotient is exactly $\Bbb{CP}^n$, as in the spherical setting. The proof of Theorem \ref{thm:cpntheorem} (by realizing it as a case of Theorem \ref{thm:constthm}) then directly gives the result of Theorem \ref{thm:RPcpntheorem}, where here we note that $\Phi=1/p$:

\begin{theorem}\label{thm:RPcpntheorem}
Consider $n\in\Bbb N_+$, $m\in\{2,3,\dots\}$, $t\in\Bbb N$, and a weighted $t$-design curve $(\beta,w)$ on $\Bbb{CP}^n$ with weight function which is bounded below by a positive constant. For any constant $c>0$ such that the functions $v:=cw|\alpha'|$ and $\widetilde v:=\sqrt{c^2w^2-1}|\beta'(s)|$ are weakly piecewise smooth and satisfy
\[v\geq|\alpha'|,\quad\int_0^1\widetilde v(s)\geq\frac1p|\phi_\beta|\]
(where $|\phi_\beta|\in[0,\pi]$ is chosen as in \eqref{eq:Phialpha}), we may construct an (unweighted) $H_{4t(t+n)}$-design curve $\gamma_{\beta,w,c}$ on the lens space $L_m^{2n+1}$ (so, by Table \ref{tab:PH}, this is a $t$-design curve on $\Bbb{RP}^{2n+1}$ when $m=2$) of length $\ell(\gamma_{\beta,w,c})=(t+1)c$. When $\beta$ has finitely many self-intersections, the same will be true of $\gamma_{\beta,w,c}$, and $\gamma_{\beta,w,c+\varepsilon}$ will then be simple for all $\varepsilon>0$.
\end{theorem}

Theorems \ref{thm:cpntheorem} (and \ref{thm:RPcpntheorem}) are central to our proof of Theorem \ref{thm:maintheorem}. This application of our constructions is discussed in Section \ref{sec:asymp}.

\subsection{From simplices to complex projective spaces}
\label{sub:simplexactual}

Fixing $n\in\Bbb N_+$, we consider the \emph{simplex action}
\[{\operatorname{T}}_\Delta:T^n\times\Bbb{CP}^n\to\Bbb{CP}^n,\quad(\theta,[p])\mapsto [e^{i\theta}p]\]
on the complex projective space $\Bbb{CP}^n$. Denoting by
\[\sqrt{\Delta^n}:=\{(s_1,\dots,s_{n+1})\in[0,\infty)^{n+1}\:|\:s_1^2+\cdots+s_{n+1}^2=1\}\]
the hyperoctant of $S^n$ (which we equip with the metric coming from its ambient Euclidean space), we consider the isometry
\begin{equation*}\label{eq:simplexdiffeo}
\Bbb{CP}^n/{\operatorname{T}}_\Delta\to\sqrt{\Delta^n},\quad [[p]]\mapsto(|p_1|,\dots,|p_{n+1}|)
\end{equation*}
under which the quotient map associated to the simplex action becomes the \emph{hyperoctant map}
\[\Pi_{\sqrt{\Delta}}:\Bbb{CP}^n\to\sqrt{\Delta^n},\quad [p]\mapsto(|p_1|,\dots,|p_{n+1}|).\]
Note that we equip $\sqrt{\Delta^n}$ with the quotient measure arising from this map, rather than its standard Riemannian measure.
We then consider the regular simplex 
\[\Delta^n:=\{(s_1,\dots,s_{n+1})\in[0,\infty)^{n+1}\:|\:s_1+\cdots+s_{n+1}=1\}\]
(which we again equip with the metric coming from its ambient Euclidean space) alongside the measure-preserving \cite[Section 2]{Kuperberg06} diffeomorphism
\[\sqrt\cdot:\Delta^n\to\sqrt{\Delta^n},\quad(s_1,\dots,s_{n+1})\mapsto(\sqrt{s_1},\dots,\sqrt{s_{n+1}}).\]
Composing the hyperoctant map with this diffeomorphism then gives rise to the \emph{simplex map}
\[\Pi_{{\Delta}}:\Bbb{CP}^n\to{\Delta^n},\quad [p]\mapsto(|p_1|^2,\dots,|p_{n+1}|^2).\]
Of course, Theorem \ref{thm:constthm} most directly gives rise to a construction which builds design curves on $\Bbb{CP}^n$ from those on the hyperoctant. We then arrive at the construction communicated by Theorem \ref{thm:simplextheorem} due to the relationship between design curves on the hyperoctant and those on the simplex communicated by Lemma \ref{lem:hyperocttosimp}:

\begin{lemma}\label{lem:hyperocttosimp}
The pair $(\alpha,w)$ of a continuous, weakly piecewise smooth, rectifiable, closed curve $[0,1]\to\Delta^n$ and a weight function $w:[0,1]\to\Bbb R$ is a weighted $t$-design curve on $\Delta^n$ if and only if the pair $(\sqrt\alpha,w|\alpha'|/|(\sqrt\alpha)'|)$ is a weighted $H_{4t(t+n)}$-design curve on $\sqrt{\Delta^n}$.
\end{lemma}

Consider the fiber integration operator ${\operatorname{I}}_{\Delta}$ defined by
\[({\operatorname{I}}_{\Delta}f)(\Pi_{{\Delta}}(p)):=\int_{T^k}({\operatorname{T}}_{\Delta})_p^*f\,d\sigma\]
for $f\in L^1(M)$, where $\sigma$ is the unit-normalization of the Riemannian measure on $T^k$. In the proof of Lemma \ref{lem:hyperocttosimp}, we make use of the observation made by Kuperberg \cite[Section 2, Proof of Theorem 4.1]{Kuperberg06} that 
\begin{equation}\label{eq:kuperbergpoly}
{\operatorname{I}}_{\Delta}(P_t(\Bbb{CP}^n))=P_t(\Delta^n).
\end{equation}

\begin{proof}[Proof of Lemma \ref{lem:hyperocttosimp}]
Lemma \ref{lem:polyprojdown} in Subsection \ref{sub:diffusion} shows that
\[I_{\sqrt\Delta}(H_{4t(t+n)}(\Bbb{CP}^n))=H_{4t(t+n)}(\sqrt{\Delta^n})\]
(where here, $I_{\sqrt{\Delta}}:=I_{\Delta}\circ(\sqrt\cdot)^*$). Combining this observation with \eqref{eq:kuperbergpoly} and Table \ref{tab:PH}, we then have
\[(\sqrt\cdot)^*\left(H_{4t(t+n)}(\sqrt{\Delta^n})\right)=P_t(\Delta^n).\]
Now, we fix $f\in H_{4t(t+n)}(\sqrt{\Delta^n})$. We then have
\begin{equation*}
\begin{split}
\int_0^1f(\sqrt\alpha(s))w(s)\frac{|\alpha'(s)|}{|(\sqrt\alpha)'(s)|}|(\sqrt\alpha)'(s)|\,ds&=\int_0^1f(\sqrt{\alpha(s)})w(s)|\alpha'(s)|\,ds \\
&=\int_0^1((\sqrt\cdot)^*f)(\alpha(s))w(s)|\alpha'(s)|\,ds.
\end{split}
\end{equation*}
This establishes the desired equivalence.
\end{proof}

Having shown Lemma \ref{lem:hyperocttosimp}, we now prove Theorem \ref{thm:simplextheorem}, which presents our general construction (Theorem \ref{thm:constthm}) in the setting where ${\operatorname T}$ is the simplex action ${\operatorname T}_\Delta$, presented in accordance with the association stated in Lemma \ref{lem:hyperocttosimp}.

\begin{proof}[Proof of Theorem \ref{thm:simplextheorem}]
Consider notation as in Theorem \ref{thm:simplextheorem} (where, for later use, we assume without loss of generality that if any coordinate $\alpha_j$ of $\alpha$  never evaluates to 0 or 1, the same will be true of the last coordinate $\alpha_{n+1}$). Lemma \ref{lem:hyperocttosimp} tells us that $(\sqrt\alpha,w|\alpha'|/|(\sqrt\alpha)'|)$ is a weighted $H_{4t(t+n)}$-design curve on $\sqrt{\Delta^n}$. Setting $\lambda:=4t(t+n)$ is then compatible with the notation of Theorem \ref{thm:constthm} when $M=\Bbb{CP}^n$ and $\operatorname T=\operatorname T_\Delta$ (so, $N=\sqrt{\Delta^n}$): from Table \ref{tab:PH}, we would then have $H_\lambda(M)=P_t(\Bbb{CP}^n)$, and the definitions of $P_t(\Bbb{CP}^n)$ and $P_t(T^k)$ make clear that
\[(\operatorname T_{\sqrt\Delta})_{[p]}^*(P_t(\Bbb{CP}^n))\subset P_t(T^k)\]
for all $[p] \in \Bbb{CP}^n$. Now, say we can pick $\phi_{\sqrt{\alpha}}$ such that 
\begin{equation}\label{eq:phieq}
\Phi_{\phi_{\sqrt{\alpha}}}=\frac\pi{t+1}.
\end{equation}
We have that 
$v$ and $\widetilde v$ as in Theorem \ref{thm:simplextheorem} exactly coincide with the functions of the same names in Theorem \ref{thm:constthm}, and we would then also have that the conditions $v$ and $\widetilde v$ are asked to satisfy in each setting will coincide. The only remaining point we would then need to guarantee before concluding that Theorem \ref{thm:constthm} (restricted to the setting of Remark \ref{rmk:unweighted}) gives rise to Theorem \ref{thm:simplextheorem} is that when any coordinate of $\alpha$ never vanishes, the design curve produced by the construction will be simple. As noted in Theorem \ref{thm:constthm}, this will be true if $\langle\phi_g\rangle$ acts freely on $\Pi_{\sqrt{\Delta}}^{-1}((\sqrt{\alpha})([0,1]))$. And in fact, this must be true, since the last coordinate of each nontrivial element of the subgroup $\langle\phi_g\rangle$ of $T^k$ will be nonvanishing, and our simplifying assumption now guarantees that the last coordinate $\alpha_{n+1}$ of $\alpha$  never evaluates to 0 or 1. Thus, the proof will be complete if we pick $\phi_{\sqrt{\alpha}}$ such that  \eqref{eq:phieq} holds. We now do exactly this.

Observe that the curve $[\sqrt\alpha]$ on $\Bbb{CP}^n$ is exactly a horizontal lift of $\sqrt\alpha$, so this horizontal lift is a closed curve. This allows us to select
\[\phi_{\sqrt\alpha}=\phi_g=2\pi\left(\frac1{t+1},\dots,\frac1{(t+1)^k}\right).\]
To assist us in computing $\Phi_{\phi_{\sqrt\alpha}}$, we consider the action
\[\widetilde{\operatorname T}_\Delta:T^n\times S^{2n+1}\to S^{2n+1},\quad(\theta,p)\mapsto e^{i\theta}p,\]
where we identify $T^n$ with the quotient of $T^{n+1}$ by the diagonal action of $T^1$ via the isomorphism $\theta\mapsto[(\theta,0)]$.
We now write $D_p:=(d(\widetilde{\operatorname T}_\Delta)_p)_0$.
Using that $\Pi_\Bbb C$ is a Riemannian submersion, we then have
\[\Phi_{\phi_{\sqrt\alpha}}=\max_{p\in S^{2n+1}}|((d\Pi_\Bbb C)_{p}\circ D_p)(\phi_\alpha)|,\]
where we note that
\[|((d\Pi_\Bbb C)_{p}\circ D_p)(v)|=|D_p(v)|^2-\langle D_p(v),ip\rangle^2.\]
For $v\in T_0T^k$, we have
\[D_p(v)=(iv_1p_1,\dots,iv_{n}p_{n},0),\]
so we can compute that
\[|((d\Pi_\Bbb C)_{p}\circ D_p)(v)|=\sum_{j=1}^{n}v_j^2|p_j|^2+0-\left(\sum_{j=1}^{n}v_j|p_j|^2+0\right)^2\]
This value is a variance, and Popoviciu's inequality on variances then gives that
\[|((d\Pi_\Bbb C)_{p}\circ D_p)(v)|\leq\frac14\left(\max_{1\leq j\leq n+1}v_j-\min_{1\leq j\leq n+1}v_j\right)^2.\]
Plugging in $v=\phi_{\sqrt{\alpha}}$, we then have
\[\Phi_{\phi_{\sqrt{\alpha}}}\leq\frac{\pi}{t+1}.\]
We can also realize this is an equality by taking 
\[p=\frac12(1,0,\dots,0,1),\]
proving \eqref{eq:phieq} and thus completing the proof.
\end{proof}

We conclude by noting that a straightforward complementary construction to Theorem \ref{thm:constthm} can, in this setting, be used to obtain novel results about $t$-design curves on simplices:

\begin{remark}\label{rmk:simpprojconst}
For any $t,n\in\Bbb N_+$ and any weighted $t$-design curve $(\beta,w)$ on $\Bbb{CP}^n$ whose speed $|\beta'|$ is nonvanishing, setting $\alpha:=\Pi_\Delta\circ\phi\circ\beta$ (for $\phi$ an isometry of $\Bbb{CP}^n$ which guarantees that $\alpha$ will lie in the interior of $\Delta^n$ at all but finitely many points), we may observe similarly to in the proof of Proposition \ref{pro:goalconstruction} that $(\alpha,w|\alpha'|/|\beta'|)$ will be a weighted $t$-design curve on $\Delta^n$. Therefore, Theorem \ref{thm:maintheorem} (or the results of Ehler \cite{Ehler26b}) give existence of weighted spherical $t$-design curves on $\Delta^n$ for all $t,n\in\Bbb N_+$.
\end{remark}

\subsection{From balls to spheres}
\label{sub:tothedisk}

Fixing $n\in\Bbb N_+$, we consider the \emph{ball action} 
\[{\operatorname T}_B:T^1\times S^n\to S^n,\quad (\theta,p_\Bbb R,p_\Bbb C)\mapsto(p_\Bbb R,e^{i\theta}p_\Bbb C)\]
on $S^n$, which we here think of as being embedded in $\Bbb C\times\Bbb R^{n-1}$. Denoting by $S^{n-1}_+$ the (closed) upper hemisphere of $S^{n-1}$, we consider the isometry
\[S^n/\operatorname T_B\to S^{n-1}_+,\quad[(p_\Bbb R,p_\Bbb C)]\mapsto(p_\Bbb R,|p_\Bbb C|),\]
under which the quotient map associated to the ball action then becomes the \emph{hemisphere map}
\[\Pi_+:S^{n}\to S^{n-1}_+,\quad (p_\Bbb R,p_\Bbb C)\mapsto(p_\Bbb R,|p_\Bbb C|).\]
Note that we equip $S^n_+$ with the quotient measure arising from this map, rather than its standard Riemannian measure.
Denoting by $B^n$ the (closed) unit ball in $\Bbb R^n$, we consider the measure-preserving diffeomorphism
\[\cdot_+:B^{n-1}\to S^{n-1}_+,\quad p\mapsto(p,\sqrt{1-p^2}).\]
Composing the hemisphere map with this diffeomorphism then gives rise to the \emph{simplex map}
\[\Pi_B:S^n\to B^{n-1},\quad (p_\Bbb R,p_\Bbb C)\mapsto p_\Bbb R.\]
As in Subsection \ref{sub:simplexactual}, Theorem \ref{thm:constthm} here most directly gives rise to a construction which builds design curves on $S^n$ from those on $S^n_+$. We arrive at the construction of Theorem \ref{thm:balls} due to the relationship between design curves on the upper hemisphere of $S^{n-1}$ and those on the ball, as described in Lemma \ref{lem:ballassociation}:

\begin{lemma}\label{lem:ballassociation}
The pair $(\beta,w)$ of a continuous, weakly piecewise smooth, rectifiable, closed curve $[0,1]\to B^{n-1}$ and a weight function $w:[0,1]\to\Bbb R$ is a weighted $t$-design curve on $B^{n-1}$ if and only if the pair $(\beta_+,w|\beta'|/|\beta_+'|)$ is a weighted $H_{t(t+n-1)}$-design curve on $S^{n-1}_+$.
\end{lemma}

In the proof of Lemma \ref{lem:ballassociation}, we make use of the observation \cite[(5.9),Lemma 5.9]{DaiXu10} made by Dai and Xu that, stated in the language of this paper, we have
\begin{equation}\label{eq:DaiXu}
(\cdot_+)^*(H_{t(t+n-1)}(S^{n-1}_+))=P_t(B^{n-1})
\end{equation}

\begin{proof}[Proof of Lemma \ref{lem:ballassociation}]
Fix $f\in H_{t(t+n-1)}(S^{n-1}_+)$. From \eqref{eq:DaiXu}, we have
\begin{equation*}
\begin{split}
\int_0^1f(\beta_+(s))w(s)\frac{|\beta'(s)|}{|(\beta_+)'(s)|}|(\beta_+)'(s)|\,ds&=\int_0^1f(\beta_+(s))w(s)|\beta'(s)|\,ds \\
&=\int_0^1((\cdot_+)^*f)(\beta(s))w(s)|\beta'(s)|\,ds.
\end{split}
\end{equation*}
This establishes the desired equivalence.
\end{proof}

Having shown Lemma \ref{lem:ballassociation}, we now prove Theorem \ref{thm:balls}, which presents our general construction (Theorem \ref{thm:constthm}) in the setting where ${\operatorname T}$ is the ball action ${\operatorname T}_B$, presented in accordance with the association stated in Lemma \ref{lem:ballassociation}.

\begin{proof}[Proof of Theorem \ref{thm:balls}]
Consider notation as in Theorem \ref{thm:balls}. Lemma \ref{lem:ballassociation} tells us that $(\beta_+,w|\beta'|/|\beta_+'|)$ is a weighted $H_{t(t+n-1)}$-design curve on $S^{n-1}_+$. Setting $\lambda:=t(t+n-1)$ is then compatible with the notation of Theorem \ref{thm:constthm} when $M=S^n$ and $\operatorname T=\operatorname T_B$ (so, $N=S^{n-1}_+$): from Table \ref{tab:PH}, we would then have $H_\lambda(M)=P_t(S^n)$, we would then certainly have
\[(T_B)_p^*(P_t(S^n))\subset P_t(T^1)\]
for all $p\in S^n$. 
Now, we may observe that $\beta_+:[0,1]\to S^{n+1}$ gives a horizontal lift of $\beta$, and that this lift is closed. Therefore, we may select
\[\phi_\alpha=\phi_g=2\pi/(t+1),\]
Now, observing (as was noted after the definition \eqref{eq:bigLambda} of $\Phi$ and $\Phi_v$) that $2\pi\Phi$ will be exactly the supremum of the circumferences of orbits of $\operatorname T_B$, we have $\Phi_{\phi_{\beta_+}}=\Phi|\phi_{\beta_+}|=2\pi/(t+1)$. We can directly see that $v$ and $\widetilde v$ as in Theorem \ref{thm:balls} exactly coincide with the functions of the same names in Theorem \ref{thm:constthm}; we can now also see that the conditions $v$ and $\widetilde v$ are asked to satisfy in each setting will coincide. Then, since $\langle\phi_g\rangle$ will certainly act freely on $\Pi^{-1}_{B}(\beta_+([0,1]))$ when $\beta$ lies only on the interior of $B^n$, we can conclude that Theorem \ref{thm:constthm} (restricted to the setting of Remark \ref{rmk:unweighted})
 exactly gives rise to Theorem \ref{thm:balls}.
\end{proof}

As in Subsection \ref{sub:simplexactual}, we conclude by noting that the aforementioned straightforward complementary construction to Theorem \ref{thm:constthm} can, in this setting, be used to obtain novel results about $t$-design curves on balls:

\begin{remark}\label{rmk:ballprojconst}
For any $t,n\in\Bbb N_+$ and any weighted $t$-design curve $(\gamma,w)$ on $S^n$ whose speed $|\gamma'|$ is nonvanishing, setting $\beta:=\Pi_B\circ\phi\circ\gamma$ (for $\phi$ an isometry of $S^n$ which guarantees that $\beta$ will lie in the interior of $B^{n-1}$ at all but finitely many points), it follows similarly to in the proof of Proposition \ref{pro:goalconstruction} that $(\beta,w|\gamma'|/|\beta'|)$ will be a weighted $t$-design curve on $B^{n-1}$. Therefore, Theorem \ref{thm:maintheorem} (or the result \cite{Ehler26b} of Ehler) give existence of weighted spherical $t$-design curves on $B^{n-1}$ for all $t,n\in\Bbb N_+$.
\end{remark}

\subsection{From manifolds to torus products}
\label{sub:products}

For any smooth Riemannian manifold $N$, setting $M:=T^k\times N$, we consider the \emph{torus-factor action}
\[{\operatorname T}_{k}:T^k\times M\to M,\quad(\theta,\theta',q)\mapsto(\theta\theta',q)\]
on $M$. Under the natural isometry $M/{\operatorname T}_{N,k}\to N$, the quotient map associated to the product action is the map
\[\Pi_{k}:M\to N,\quad (\theta,q)\mapsto q.\]
The instance of Theorem \ref{thm:constthm} corresponding to this action is the simplest iteration of this general construction. Specifically, for a $t$-design curve $\alpha$ on $N$, it produces the $t$-design curve
\begin{equation*}\label{eq:productconst}
\gamma_{\alpha}:[0,1]\to M,\quad s\mapsto (2\pi s(1,t+1,\dots,(t+1)^{k-1}),(\alpha\circ r)(s))
\end{equation*}
on $M$.
This instance was first presented in past work \cite[Section 3]{Lindblad24} of the author, where it was observed that the application of this construction with $N=S^1$ and $\alpha$ the curve $[0,1]\to S^1$ taking $\theta\mapsto 2\pi\theta$ gives rise to an explicit construction of an asymptotically optimal sequence
\[\gamma_{t}:[0,1]\to T^{k+1},\quad s\mapsto2\pi s(1,t+1,\dots,(t+1)^k)\]
of $t$-design curves on $T^{k+1}$. In fact, the length 
\[\ell(\gamma_t)=2\pi\sqrt{\frac{(t+1)^{2(k+1)}-1}{t(t+2)}}\]
of these curves was recently shown by Ehler to be the exact optimal minimum length of a $t$-design curve on $T^{k+1}$ \cite{Ehler26c}.

\section{Lifting design curves: the general construction}
\label{sec:general}

As in Subsection \ref{sub:torus}, we consider a smooth isometric torus action ${\operatorname{T}}:T^k\times M\to M$ on a smooth compact connected Riemannian manifold $M$ and denote by $N:=M/{\operatorname{T}}$ the quotient of $M$ by this action. This section is devoted to proving Theorem \ref{thm:constthm} (whose statement can be found at the beginning of Section \ref{sec:specific}), which communicates the general ``lifting'' construction of central interest in this work that builds a weighted $H_\lambda$-design curve $(\gamma_{\alpha,v},w_{\alpha,v})$ on $M$ with prescribed speed $|\gamma'_{\alpha,v}|$ from a weighted $H_\lambda$-design curve $(\alpha,w)$ on $N$.

We first prove Proposition \ref{pro:goalconstruction} in Subsection \ref{sub:diffusion}, which gives criteria which, when satisfied by a curve $\gamma:[0,1]\to M$ on a smooth Riemannian manifold which admits a smooth isometric torus action, allows us to pick a weight function which realizes $\gamma$ as the curve data of a weighted $H_\lambda$-design curve on $M$. We then apply a geometric construction to build a curve of the form of interest in the stated in Theorem \ref{thm:constthm} from $(\alpha,w)$ as in the theorem to complete the proof of the theorem in Subsection \ref{sub:liftsub}. 

\subsection{Design curves and torus actions}
\label{sub:diffusion}

We consider $M$, $\operatorname T$, $N$, $\lambda$, and $t$ as in Theorem \ref{thm:constthm}. The goal of this subsection is to prove Proposition \ref{pro:goalconstruction}, which states that we may pick a weight function realizing $\gamma$ as the curve data of a $H_\lambda$-design curve for any admissible curve $\gamma:[0,1]\to M$ whose projection to $N$ can be realized as a weighted $H_\lambda$-design curve on $N$ and whose image can be realized as the orbit of a path in $M$ under the subgroup $\langle\phi\rangle$ of $T^k$, where $\phi$ is any element of $T^k$ whose $j$th entry $\phi_j$ has order $(t+1)^j$. We then build such a weighted $H_\lambda$-design curve $(\gamma_{\alpha,v},w_{\alpha,v})$ (which we can take to have a prescribed speed $v$) from a given weighted $H_\lambda$-design curve $(\alpha,w)$ to verify Theorem \ref{thm:constthm} in Subsection \ref{sub:liftsub}.

\begin{proposition}\label{pro:goalconstruction}
We fix $M$, $\operatorname T$, $N$, $\lambda$, $t$, and $r$ as in Theorem \ref{thm:constthm}, and write $r^{-1}(s):=s/(t+1)^k$ for $s\in[0,1]$. Consider a continuous, weakly piecewise smooth, rectifiable, closed curve $\gamma:[0,1]\to M$. Say we have
\begin{equation}\label{eq:gammatranslate}
\gamma\left(s+\frac1{(t+1)^k}\right)={\operatorname{T}}_\phi(\gamma(s))\quad\text{for}\quad s\in\left[0,1-\frac1{(t+1)^k}\right],
\end{equation}
where $\phi$ is some element of $T^k$ whose $j$th entry $\phi_j$ has order $(t+1)^j$. For $\alpha:=\Pi\circ\gamma\circ r^{-1}$, say also that there exists some $w:[0,1]\to\Bbb R$ such that $(\alpha,w)$ is a weighted $H_{\lambda}$-design curve on $N$. Then, $(\gamma,((w|\alpha'|)\circ r)/|\gamma'|)$ will be a weighted $H_\lambda$-design curve on $M$.
\end{proposition}

To prove Proposition \ref{pro:goalconstruction}, we present relevant lemmas which communicate straightforward facts about diffusion polynomials and smooth isometric torus actions. To this end, with notation as in the proposition, we consider the fiber integration operator ${\operatorname{I}}$ defined by
\begin{equation}\label{eq:Ieq}
({\operatorname{I}}f)(\Pi(p)):=\int_{T^k}{\operatorname{T}}_p^*f\,d\sigma
\end{equation}
for $f\in L^1(M)$, where $\sigma$ is the unit-normalization of the Riemannian measure on $T^k$. We first verify Lemma \ref{lem:integratenice}, which shows that one may compute the average of an arbitrary diffusion polynomial $f\in H_\lambda(M)$ by first computing the average $({\operatorname{I}}f)(\Pi(p))$ of ${\operatorname{T}}_p^*f$ on $T^k$ for each $p\in M$, and then computing the average of ${\operatorname{I}}f$ on $N$. We then verify Lemmas \ref{lem:polyprojdown} and \ref{lem:toruslem}, which respectively show that ${\operatorname{I}}f\in H_\lambda(N)$ and ${\operatorname{T}}_p^*f\in H_{\Phi^2\lambda}(T^k)$ (where $\Phi^2$ is the constant defined in \eqref{eq:bigLambda} which depends on ${\operatorname{T}}$).

\begin{lemma}\label{lem:integratenice}
For $f\in L^1(M)$, we have ${\operatorname{I}}f\in L^1(N)$ and
\[\int_M f\,d\mu=\int_N{\operatorname{I}}f\,d\nu.\]
\end{lemma}

\begin{proof}
By the definition of the pushforward measure $\nu:=\Pi_*\mu$, Fubini's theorem \cite{Fubini07}, and our assumption that ${\operatorname{T}}_\theta$ is an isometry for each $\theta\in T^k$, we have
\begin{equation*}
\begin{split}
\int_N{\operatorname{I}}f\,d\nu&=\int_M\Pi^*({\operatorname{I}}f)\,d\mu \\
&=\int_M\int_{T^k}({\operatorname{T}}_\theta^*f)(p)\,d\sigma(\theta)\,d\mu(p) \\
&=\int_{T^k}\int_M({\operatorname{T}}_\theta^*f)(p)\,d\mu(p)\,d\sigma(\theta) \\
&=\int_M f\,d\mu
\end{split}
\end{equation*}
completing the proof. 
\end{proof}

We now present verifications of Lemmas \ref{lem:polyprojdown} and \ref{lem:toruslem}, which respectively assert that ${\operatorname{I}}f\in H_\lambda(N)$ and ${\operatorname{T}}_p^*f\in H_{\Phi^2\lambda}(T^k)$ for all $f\in H_\lambda(M)$. To this end, for any eigenfunction $f\in H_{=l}(M)$ of $\Delta_M$ of eigenvalue $l$ and $p\in M$, we may consider the Fourier decomposition
\begin{equation}\label{eq:Fourier}
({\operatorname{T}}_p^*f)(\theta)=\sum_{m\subset\Bbb Z^k} F_m(p)e^{im\cdot\theta},\quad F_m:=\int_{T^k}({\operatorname{T}}_\theta^*f)e^{-im\cdot\theta}\,d\sigma(\theta)
\end{equation}
of ${\operatorname{T}}_p^*f\in L^2(T^k)$. Because ${\operatorname{T}}_\theta$ is an isometry for each $\theta\in T^k$, we have 
\[\Delta_M({\operatorname{T}}_\theta^*f)={\operatorname{T}}_\theta^*(\Delta_Mf),\]
so differentiating under the integral sign, we have
\begin{equation}\label{eq:Fourierefunc}
\begin{split}
\Delta_MF_m&=\int_{T^k}\Delta_M({\operatorname{T}}_\theta^*f)e^{-im\cdot\theta}\,d\sigma(\theta) \\
&=\int_{T^k}{\operatorname{T}}_\theta^*(\Delta_Mf)e^{-im\cdot\theta}\,d\sigma(\theta) \\
&=l\int_{T^k}({\operatorname{T}}_\theta^*f)e^{-im\cdot\theta}\,d\sigma(\theta) \\
&=lF_m,
\end{split}
\end{equation}
meaning that $F_m\in H_{=l}(M)$. We apply this observation in the proofs of Lemmas \ref{lem:polyprojdown} and \ref{lem:toruslem}.

\begin{lemma}\label{lem:polyprojdown}
For any $l\in[0,\infty)$, we have
\[{\operatorname{I}}\left(H_{=l}(M)\right)=H_{=l}(N).\]
\end{lemma}

\begin{proof}
We consider $f\in H_{=l}(M)$ and $F_0$ as in \eqref{eq:Fourier}. We have
\[\Pi^*({\operatorname{I}}f)=\int_{T^k}{\operatorname{T}}_\theta^*f\,d\sigma(\theta)=F_0,\]
so by \eqref{eq:Fourierefunc}, we have 
\[\Delta_M(\Pi^*({\operatorname{I}}f))=l\Pi^*({\operatorname{I}}f).\]
Therefore, by \eqref{eq:altdef}, we have
\[{\operatorname{I}}\left(H_{=l}(M)\right)\subseteq H_{=l}(N).\]
Now, consider $g\in H_{=l}(N)$, so \eqref{eq:altdef} shows that $\Pi^*g\in H_{=l}(M)$. Then, because ${\operatorname{I}}\circ\Pi^*$ is the identity we have ${\operatorname{I}}(\Pi^*g)=g$, so $g\in{\operatorname{I}}(H_{=l}(M))$. Thus, we have
\[{\operatorname{I}}\left(H_{=l}(M)\right)\supseteq H_{=l}(N),\]
completing the proof.
\end{proof}

\begin{lemma}\label{lem:toruslem}
With $\Phi$ as in \eqref{eq:bigLambda}, for any $\lambda\in[0,\infty)$ and $p\in M$, we have
\begin{equation*}\label{eq:fiberpolydegree}
{\operatorname{T}}_p^*\left(H_\lambda(M)\right)\subset H_{\lfloor\Phi^2\lambda\rfloor}(T^k).
\end{equation*}
\end{lemma}

Note that a verification of this observation can be found in work \cite[Proof of Theorem 4.1]{Jammes16} of Jammes. For completeness, we provide another such verification here, employing a strategy inspired by that of Jammes.

\begin{proof}
Fixing $\lambda\in\Bbb N$, we consider any $l\in[0,\lambda]$, $f\in H_{=l}(M)$, and $p\in M$. 
We have that
\begin{equation*}\label{eq:pullbackoffourier}
\begin{split}
({\operatorname{T}}_p^*F_m)(\theta)&=\int_{T^k}({\operatorname{T}}_{\theta'}^*f)({\operatorname{T}}_\theta(p))e^{-im\cdot\theta'}\,d\sigma(\theta') \\
&=\int_{T^k}({\operatorname{T}}_{\theta'}^*f)(p)e^{-im\cdot(\theta'-\theta)}\,d\sigma(
\theta') \\
&=\left(\int_{T^k}({\operatorname{T}}_{\theta'}^*f)(p)e^{-im\cdot\theta'}\,d\sigma(
\theta')\right)e^{im\cdot\theta} \\
&=F_me^{im\cdot\theta},
\end{split}
\end{equation*}
so writing
\[(\Theta_j)_p:=(d{\operatorname{T}}_p)_0\left(\frac{\partial}{\partial\theta_j}\right),\]
we can compute
\begin{equation*}\label{eq:derivativeofFourier}
(\Theta_jF_m)(p)=\frac{\partial}{\partial\theta_j}({\operatorname{T}}_p^*F_m)=im_jF_m(p).
\end{equation*}
We can therefore apply the dual-norm formula and the definition \eqref{eq:bigLambda} of $\Phi$ to compute
\begin{equation*}\label{eq:dualnorm}
\begin{split}
|m|^2|F_m|^2&=\sum_{j=1}^{k}|\Theta_jF_m|^2 \\
&=\max_{c\in S^{k-1}}\left|\sum_{j=1}^kc_j\Theta_jF_m\right|^2 \\
&=\max_{c\in S^{k-1}}\left|\left\langle\nabla F_m,\sum_{j=1}^kc_j\Theta_j\right\rangle\right|^2 \\
&\leq\max_{c\in S^{k-1}}\left|\sum_{j=1}^kc_j\Theta_j\right|^2|\nabla F_m|^2 \\
&\leq\Phi^2|\nabla F_m|^2.
\end{split}
\end{equation*}
Moreover, integration by parts and \eqref{eq:Fourierefunc} give us that
\begin{equation*}\label{eq:gradienteq}
\int_M|\nabla F_m|^2\,d\mu=\int_M(\Delta_MF_m)\overline{F_m}\,d\mu=l\int_M|F_m|^2\,d\mu.
\end{equation*}
Therefore, we have
\[|m|^2\int_M|F_m|^2\,d\mu\leq \Phi^2l\int_M|F_m|^2\,d\mu,\]
so $F_m=0$ whenever $|m|^2> \Phi^2l$. Therefore,
\[({\operatorname{T}}_p^*f)(\theta)=\sum_{|m|^2\leq \Phi^2 l}F_m(p)e^{im\cdot\theta},\]
which we can directly observe lies in 
\[H_{\lfloor\Phi^2l\rfloor}(T^k)\subset H_{\lfloor\Phi^2\lambda\rfloor}(T^k).\]
\end{proof}

We now discuss a notable example of a $t$-design set on $T^k$. 
In light of Lemma \ref{lem:toruslem} and the inclusion \eqref{eq:polyinclusion} , for any $f\in H_\lambda(M)$ (for $\Phi^2\lambda\leq t^2$) and $p\in M$, we may compute $({\operatorname{I}}f)(\Pi(p))$ by averaging ${\operatorname{T}}_p^*f$ on this set. We apply this observation in the proof of Proposition \ref{pro:goalconstruction}.

\begin{lemma}\label{lem:design}
Fixing $t\in\Bbb N$ alongside any element $\phi$ of $T^k$ whose $j$th entry $\phi_j$ has order $(t+1)^j$. The subgroup of $T^k$ generated by $\phi$ is a $t$-design set on $T^k$.
\end{lemma}

\begin{proof}
Because
\[\frac1{(t+1)^k}\sum_{j=1}^{(t+1)^k}e^{j0\cdot\phi}=1=\int_{T^k}1\,d\sigma,\]
we need only show that 
\begin{equation*}
\begin{split}
\frac1{(1+t)^k}&\sum_{j=1}^{(t+1)^k}e^{ijm\cdot\phi}=\int_{T^k}e^{im\cdot\theta}\,d\sigma(\theta) \\
&=\frac1{(2\pi)^{k-k'+1}}\int_{T^{k'-1}}e^{i(m_{1}\theta_{1}+\cdots+m_{k'-1}\theta_{k'-1})}\,d\sigma(\theta)\int_{0}^{2\pi}e^{im_{k'}\theta_{k'}}\,d\theta_{k'}  \\
&=0
\end{split}
\end{equation*}
for $m\in\Bbb Z$ satisfying $|m_j|\leq t$ for all $j\in\{1,\dots,k\}$, where here $k'$ is the last element of $\{1,\dots,k\}$ such that $m_{k'}\neq0$. Picking such $m$ and $k'$, we have that $e^{i(t+1)^{k'-1}m_{k'}\phi_{k'}}$ is a $(t+1)$-st root of unity, so
\[\sum_{j'=0}^{t}e^{i(t+1)^{k'-1}j'm_{k'}\phi_{k'}}=0.\]
Thus,
\begin{equation*}
\begin{split}
&\sum_{j=1}^{(t+1)^k}e^{ijm\cdot \phi}=\sum_{j=1}^{(t+1)^k}e^{ij(m_{1}\phi_{1}+\cdots+m_{k'}\phi_{k'})} \\
&=(t+1)^{k-k'}\sum_{j=1}^{(t+1)^{k'-1}}\left(e^{ij(m_{1}\phi_{1}+\cdots +m_{k'}\phi_{k'})}\sum_{j'=0}^{t}e^{i(t+1)^{k'-1}j'm_{k'}\phi_{k'}}\right) \\
&=0
,
\end{split}
\end{equation*}
as desired.
\end{proof}

Having verified Lemmas \ref{lem:integratenice}, \ref{lem:polyprojdown}, \ref{lem:toruslem}, and \ref{lem:design}, we now are prepared to prove Proposition \ref{pro:goalconstruction}.

\begin{proof}[Proof of Proposition \ref{pro:goalconstruction}]
Fix notation as in the proposition statement alongside any $f\in H_\lambda(M)$. The proof will then be complete if we verify that
\begin{equation}\label{eq:tdesigneqpf}
\int_{0}^1f(\gamma(s))((w|\alpha'|)\circ r)(s)\,ds=\int_M f\,d\mu_M.
\end{equation}
Applying a change of variables $s\mapsto r^{-1}(s)$ and \eqref{eq:gammatranslate}, we can see that
\begin{equation*}
\begin{split}
\int_{0}^1f(\gamma(s))&((w|\alpha'|)\circ r)(s)\,ds \\
&=\sum_{j=0}^{(t+1)^k-1}\int_{j/(t+1)^k}^{(j+1)/(t+1)^k}f(\gamma(s))((w|\alpha'|)\circ r)(s)\,ds \\
&=\int_0^1\frac1{(t+1)^k}\sum_{j=0}^{(t+1)^k-1}f(({\operatorname{T}}_{j\phi}\circ\gamma\circ r^{-1})(s))w(s)|\alpha'(s)|\,ds \\
&=\int_0^1\frac1{(t+1)^k}\sum_{j=0}^{(t+1)^k-1}({\operatorname{T}}_{(\gamma\circ r^{-1})(s)}^*f)(\phi^j)w(s)|\alpha'(s)|\,ds.
\end{split}
\end{equation*}
Lemma \ref{lem:design} states that the subgroup of $T^k$ generated by $\phi$ will be a $t$-design set on $T^k$, so since we have by assumption that $\operatorname T_p^*f\in P_t(T^k)$ (which we can see from Lemma \ref{lem:toruslem} and \eqref{eq:polyinclusion} will be true with $t=\lfloor\Phi\sqrt{\lambda}\rfloor$),
\begin{equation*}
\frac1{(t+1)^k}\sum_{j=1}^{(t+1)^k}({\operatorname T}_p^*f)(\phi^j)=({\operatorname{I}}f)(\Pi(p))
\end{equation*}
for any $p\in M$, where we have ${\operatorname{I}}$ as in \eqref{eq:Ieq}. Writing $\alpha=\Pi\circ\gamma\circ r^{-1}$, we have then shown that
\[\int_{0}^1f(\gamma(s))w_{\gamma}(s)|\gamma'(s)|\,ds=\int_0^1({\operatorname{I}}f)(\alpha(s))w(s)|\alpha'(s)|\,ds.\]
Because $(\alpha,w)$ is a weighted $H_\lambda$-design curve on $N$ and Lemma \ref{lem:polyprojdown} shows that ${\operatorname{I}}f\in H_\lambda(N)$, we have
\[\int_0^1({\operatorname{I}}f)(\alpha(s))w(s)|\alpha'(s)|\,ds=\int_N{\operatorname{I}}f\,d\nu=\int_Mf\,d\mu,\]
and Lemma \ref{lem:integratenice} then proves \eqref{eq:tdesigneqpf}, completing the proof.
\end{proof}

\subsection{The general ``lifting'' construction}
\label{sub:liftsub}

In this subsection, we prove Theorem \ref{thm:constthm}. To this end, we first consider the decomposition
\begin{equation}\label{eq:orthogdecomplift}
T_xM\cong T_x(\Pi^{-1}(y))\oplus (T_x(\Pi^{-1}(y)))^\perp
\end{equation}
for $x\in M_0$ and $y:=\Pi(x)\in N_0$.
The restriction
\[d\Pi_x:(T_x(\Pi^{-1}(y)))^\perp\to T_yN\]
of the differential of $\Pi$ at $x$ then has inverse we denote by 
\[\iota_x:T_yN\to (T_x(\Pi^{-1}(y)))^\perp\]
which satisfies
\begin{equation*}\label{eq:inclusioneq}
d\Pi_x\circ\iota_x=\operatorname{id}_{T_yN},\quad |\iota_x(v)|=|v|,
\end{equation*}
where $\operatorname{id}_{T_yN}$ is the identity map on $T_yN$. We first present Lemma \ref{lem:HZ}, which allows us to horizontally lift a curve $\alpha:[0,1]\to N$ to a curve $\widetilde\alpha:[0,1]\to M$ satisfying $\widetilde\alpha'=\iota_{\widetilde\alpha}\alpha'$. We then use $\widetilde\alpha$ to construct $\gamma_{\alpha,v}$ as in Theorem \ref{thm:constthm}. The construction of $\gamma_{\alpha,v}$, combined with Proposition \ref{pro:goalconstruction}, will make apparent that $(\gamma_{\alpha,v})$ will be a weighted $H_\lambda$-design curve on $M$ whose speed and simplicity will be as desired in the theorem.

\begin{lemma}\label{lem:HZ}
Take a continuous, weakly piecewise smooth, rectifiable curve $\alpha:[0,1]\to N$. We may consider a continuous, weakly piecewise smooth, rectifiable curve $\widetilde\alpha$ satisfying
\begin{equation}\label{eq:HZeq}
\Pi\circ\widetilde\alpha=\alpha,\quad \widetilde\alpha'=\iota_{\widetilde\alpha}(\alpha').
\end{equation}
\end{lemma}

\begin{proof}
Consider notation as in the lemma statement. By weak piecewise-smoothness, there exists a partition $0=s_0<\cdots<s_m=1$ such that for each $j\in\{0,\dots,m-1\}$, the map 
\[\alpha_j:=\alpha|_{(s_j,s_{j+1})}:(s_j,s_{j+1})\to N_{0}\] 
is smooth. For each such $j$, we may then consider a horizontal lift $\widetilde\alpha_j:(s_j,s_{j+1})\to M_0$ of $\alpha_j$ satisfying 
\[\lim_{s\mapsto s_j^-}\widetilde\alpha_j(s)=\lim_{s\mapsto s_j^+}\widetilde\alpha_{j-1}(s),\] 
so we have that $\alpha_j$ is smooth and
\[\Pi\circ\widetilde\alpha_j=\alpha_j,\quad \widetilde\alpha_j'(s)=\iota_{\widetilde\alpha_j(s)}(\alpha_j'(s)).\]
(for example, see prior work \cite[Lemma 2.1]{Lindblad24} of the author). Concatenating these curves and extending them continuously to $\{s_0,\dots,s_m\}\subset[0,1]$, we get exactly $\alpha$ as desired.
\end{proof}

Having verified Lemma \ref{lem:HZ}, we are now ready to complete our proof of Theorem \ref{thm:constthm}, which will combine a geometric construction with an appeal to Proposition \ref{pro:goalconstruction} to provide the desired result.

\begin{proof}[Proof of Theorem \ref{thm:constthm}]
Fix notation as in the theorem statement and $\widetilde\alpha$ as in Lemma \ref{lem:HZ} (and as in \eqref{eq:Phialpha}). We will construct a continuous, weakly piecewise smooth, rectifiable curve 
\begin{equation}\label{eq:widetildealpha}
\widetilde\alpha_v={\operatorname{T}}_{a\phi_\alpha+b\varphi}\circ\widetilde\alpha
\end{equation}
for $\phi_\alpha$ as in \eqref{eq:Phialpha} alongside certain $\varphi\in T^k$ and weakly piecewise smooth functions $a,b:[0,1]\to\Bbb R$. These elements will be chosen to guarantee that 
\begin{equation}\label{eq:Tgeq}
\widetilde\alpha_v(1)={\operatorname{T}}_{\phi_g}(\widetilde\alpha_v(0))
\end{equation}
for $\phi_g$ as in \eqref{eq:Phialpha} (whose $j$th entry has order $(t+1)^j$), to guarantee that we have $|\widetilde\alpha_v'|=v$, and to guarantee that if $\alpha$ has finitely many self-intersections, \eqref{eq:vass} is a strict inequality, $v>|\alpha'|$, and the subgroup $\langle\phi_g\rangle\subset T^k$ acts freely on $\Pi^{-1}(\alpha([0,1]))$, $\widetilde\alpha_v|_{[0,1)}$ will have no self-intersections and no intersections with $T_{j\phi_g}\circ\widetilde\alpha_v|_{[0,1)}$ for any $j\in\{1,\dots,(t+1)^k-1\}$. We will then concatenate $(t+1)^k$ rotated copies of $\widetilde\alpha$ and reparameterize to produce a continuous, weakly piecewise smooth, rectifiable, closed curve
\begin{equation}\label{eq:biggammaconst}
\gamma_{\alpha,v}:={\operatorname{T}}_{2\pi (g_1q_1,\dots,g_kq_k)}\circ\widetilde\alpha_{v}\circ r\quad\text{for}\quad q_j(s):=\frac{\lfloor(t+1)^ks\rfloor}{(t+1)^j}.
\end{equation}
This curve will then satisfy 
\[|\gamma_{\alpha,v}'|=(t+1)^kv\circ r,\] 
will have finitely many self-intersections if the same is true of $\alpha$, and will be simple if $\alpha$ has finitely many self-intersections, \eqref{eq:vass} is a strict inequality, $v>|\alpha'|$, and the subgroup $\langle\phi_g\rangle\subset T^k$ acts freely on $\Pi^{-1}(\alpha([0,1]))$. We will be able to verify that \eqref{eq:gencovradbound} is satisfied. Moreover, setting $\gamma=\gamma_{\alpha,v}$ and $\phi=\phi_g$, this construction will then guarantee that the antecedent of Proposition \ref{pro:goalconstruction} will be satisfied, meaning that $(\gamma_{\alpha,v},w_{\alpha,v})$ will be a weighted $H_\lambda$-design curve on $M$. This observation will complete the proof.

Because $\alpha:[0,1]\to N$ is weakly piecewise smooth, there will be only finitely many $s\in[0,1]$ such that $\alpha(s)\not\in N_0\cup N_{T^k}$, where $N_{T^k}$ is the image of the fixed points of $\operatorname T$ under $\Pi$. The union of the stabilizers of $\alpha(s)$ under $\operatorname T$ for such $s$ will then have dense complement $U$ in $T^k$. Setting $D_s(d\operatorname T_{\widetilde\alpha(s)})_0$, for any $\varphi\in U$, we have $|D_s(\varphi)|>0$ for all $s\in[0,1]$ such that $\alpha(s)\not\in N_{T^k}$.

We first briefly consider the case where there exists some $s\in[0,1]$ such that $\alpha(s)\in N_{T^k}$. We consider a partition $0=s_0<\cdots<s_m=1$ of $[0,1]$ arising from the union of $\{0,1\}$ with the set of points $s\in[0,1]$ for which $\alpha(s)\in N_{T^k}$.
Note that if $\alpha(s)\in N_{T^k}$, the concatenation of $\widetilde\alpha|_{[0,s_{m-1}]}$ and $\operatorname T_{\phi_\alpha}\circ\widetilde\alpha|_{[s_{m-1},1]}$ will be a horizontal lift of $\alpha$ as in Lemma \ref{lem:HZ}; in view of this, for any $\phi_g$, we arrange that $\phi_\alpha=0$ if $\alpha(s)\in N_{T^k}$ for any $s\in[0,1]$. We are then certainly free to set $a=0$. Selecting any nonzero $\varphi\in U$ and considering 
\[\widetilde v:=\sqrt{v^2-|\alpha'|^2}\]
as in the theorem statement, we then define
\[b(s):=\int_{s_j'}^s\frac{\widetilde v(s')}{|D_{s'}(\varphi)|}\,ds,\] 
for $s\in(s_j,s_{j+1})$. Here, $s_j'\in[s_j,s_{j+1}]$ is chosen for each $j$ such that $\alpha(s_{j}')\not\in N_{T^k}$, and such that $s_0'=0$ and $s_m'=1$ if $\alpha(0)\not\in N_{T^k}$ (so, we have $b(0)=b(1)=0$ if $\alpha(0)\not\in N_{T^k}$). This completes our construction of the curve $\widetilde\alpha_v$ in \eqref{eq:widetildealpha}.

We now build $\widetilde\alpha_v$ in the case of primary interest where $\alpha(s)\not\in N_{T^k}$ for all $s\in[0,1]$.
To begin, we first will select $\varphi\in T^k$. 
Setting
\[V:=\int_0^1\widetilde v(s)\,ds,\]
when $V=0$, we set $a=b=0$ and $\varphi=0$. Otherwise,
we denote by $B_{V/(2\Phi)}(\phi_\alpha)$ the ball of radius $V/(2\Phi)$ about $\phi_\alpha\in\Bbb R^k$. The set $U\cap B_{V/(2\Phi)}(\phi_\alpha)$  is then nonempty; we take $\varphi$ to be any nonzero element of this set. Because $\varphi\in U$, we then have $|D_s(\varphi)|>0$ for all $s\in[0,1]$.
Moreover, because $\varphi\in B_{V/(2\Phi)}(\phi_\alpha)$, we may observe for later use that
\begin{equation}\label{eq:imagesareclose}
|D_s(\phi_\alpha)-D_s(\varphi)|\leq\Phi|\phi_\alpha-\varphi|\leq\frac V2.
\end{equation}

Having selected $\phi_\alpha$ in \eqref{eq:Phialpha} and now $\varphi$, we now build $a$ and $b$. Recall that we desire to arrange that $|\widetilde\alpha_v'|=v$ for $\widetilde\alpha_v$ as in \eqref{eq:widetildealpha}. In fact, we can see from the decomposition \eqref{eq:orthogdecomplift} and from \eqref{eq:HZeq} that
\begin{equation*}\label{eq:alphaspeed}
|\widetilde\alpha_v'(s)|^2=|\alpha'(s)|^2+|D_s(a'(s)\phi_\alpha+b'(s)\varphi)|^2,
\end{equation*}
so we will have $|\widetilde\alpha_v'(s)|=v(s)$ exactly when 
\begin{equation}\label{eq:vspeedeq}
0=|D_s(a'(s)\phi_\alpha+b'(s)\varphi)|^2-(v(s)^2-|\alpha'(s)|^2).
\end{equation}
For all $s\in[0,1]$ such that $v(s)=|\alpha'(s)|$, we set $a'(s)=b'(s)=0$. Fixing any other $s\in[0,1]$ and setting \
\[a(s):=\frac1V\int_0^s\widetilde v(s')\,ds'\]
(which we note is weakly piecewise smooth by assumption), we then have that \eqref{eq:vspeedeq} is equivalent to that $c(s)=b'(s)/a'(s)$ solves the quadratic equation
\begin{equation}\label{eq:quadratic}
\begin{split}
0&=|D_s(\phi_\alpha+c(s)\varphi)|^2-V^2 \\
&=|D_s(\varphi)|^2c(s)^2+2\langle D_s(\phi_\alpha),D_s(\varphi)\rangle c(s)+|D_s(\phi_\alpha)|^2-V^2
\end{split}
\end{equation}
for all $s\in[0,1]$ such that $v(s)>|\alpha'(s)|$. The quadratic formula shows this equation has solutions
\[c_\pm(s):=\frac{-B(s)\pm\sqrt{B(s)^2-4A(s)C(s)}}{2A(s)},\]
where we set
\[A(s):=|D_s(\varphi)|^2,\quad B(s):=2\langle D_s(\phi_\alpha),D_s(\varphi)\rangle,\quad C(s):=|D_s(\phi_\alpha)|^2-V^2.\]
For all $s\in[0,1]$, \eqref{eq:vass} shows that
\begin{equation*}\label{eq:Cequation}
C(s)\leq \Phi_{\phi_\alpha}^2-V^2\leq0,
\end{equation*}
so $A(s)C(s)\leq0$. Therefore, the above roots $c_\pm(s)\in\Bbb R$ are well-defined and satisfy $c_-(s)\leq0\leq c_+(s)$.
Moreover, \eqref{eq:vass} is a strict inequality we will then have $C(s)<0$, so since $A(s)>0$ for all $s\in[0,1]$, we will then have $c_-(s)<0<c_+(s)$. Finally, from the polarization identity and \eqref{eq:imagesareclose}, we can see that the quadratic on the right-hand side of \eqref{eq:quadratic} takes a negative value at $c(s)=-1$. Therefore, since $A(s)>0$, the roots $c_\pm$ of this quadratic will necessarily be distinct, meaning that $B^2-4AC$ will be strictly positive and thus that the roots $c_\pm$ of this quadratic are guaranteed to be weakly piecewise smooth.
Therefore, writing $d_\pm:=a'c_\pm$, we will have that each $d_\pm$ is weakly piecewise smooth and that 
\begin{equation}\label{eq:dineq}
d_-\leq0\leq d_+.
\end{equation}
Moreover, if \eqref{eq:vass} is a strict inequality and $v>|\alpha'|$, the inequalities in \eqref{eq:dineq} will be strict.

We now complete our construction of $b$. Specifically, considering disjoint subsets $I_{+,\delta,\varepsilon}$ and $I_{i,\delta,\varepsilon}$ of $[0,1]$ whose union covers all but a finite subset of $[0,1]$, we will define $b_{\delta,\varepsilon}$ to be the integral of the function which is defined to be $d_\pm$ on $I_{\pm,\delta,\varepsilon}$. These intervals will vary as the constants $\delta$ and $\varepsilon$ vary, and we will show we can consider a function $\varepsilon(\delta)$ for $\delta$ in some open interval such that $b_{\delta,\varepsilon(\delta)}(1)=0$ for all such $\delta$, guaranteeing that \eqref{eq:Tgeq} will be satisfied with $b=b_{\delta,\varepsilon(\delta)}$ for any such $\delta$ since we have arranged that $a(1)=1$. When $\alpha$ has finitely many self-intersections, \eqref{eq:vass} is a strict inequality, $v>|\alpha'|$, and the subgroup $\langle\phi_g\rangle\subset T^k$ acts freely on $\Pi^{-1}(\alpha([0,1]))$, we will then demonstrate that the restriction of the curve
\begin{equation*}\label{eq:alphadelta}
\widetilde\alpha_{\delta,\varepsilon}:={\operatorname{T}}_{a\phi_\alpha+b_{\delta,\varepsilon}\varphi}
\circ\widetilde\alpha
\end{equation*}
to $[0,1)$ will have no self-intersections and no intersections with ${\operatorname{T}}_{j\phi_g}\circ\widetilde\alpha_{\delta,\varepsilon}|_{[0,1)}$ ($j\in\{1,\dots,(t+1)^k-1\}$) for some such $\delta$ and for $\varepsilon=\varepsilon(\delta)$. Setting $b:=b_{\delta,\varepsilon}$, we will then have $\widetilde\alpha_v=\widetilde\alpha_{\delta,\varepsilon}$, completing our construction of $\widetilde\alpha_v$ and making it straightforward to verify that our constructed $\widetilde\alpha_v$ satisfies the desired properties outlined at the beginning of the proof. To this end, consider the partition $0=s_0<\cdots<s_m=1$ of $[0,1]$ arising from the union of $\{0,1\}$ with an arbitrary point of $[0,1]$ (to ensure $m>1$), the $s\in[0,1]$ such that $\alpha(s)\in N_{T^k}$, and, if $\alpha$ has finitely many self-intersections, the self-intersection points of $\alpha$. For $\delta,\varepsilon\in[0,1]$, we then consider
\begin{gather*}
r_{j,\delta}:=s_{j-1}+\delta(s_j-s_{j-1})\quad\text{for}\quad j\in\{1,\dots,m-1\}, \\
r_{m,\varepsilon}:=s_{m-1}+\varepsilon(1-s_{m-1}).
\end{gather*}
Setting
\[I_{+,\delta,\varepsilon}:=\bigcup_{j=1}^{m-1}(s_{j-1},r_{j,\delta})\cup(s_{m-1},r_{m,\varepsilon}),\quad I_{-,\delta,\varepsilon}:=\bigcup_{j=1}^{m-1}(r_{j,\delta},s_j)\cup(r_{m,\varepsilon},s_m),\]
we consider the unique continuous function $b_{\delta,\varepsilon}:[0,1]\to\Bbb R$ satisfying
\[b_{\delta,\varepsilon}(0)=0,\quad b_{\delta,\varepsilon}'(s)=d_{\pm}(s)\quad\text{for}\quad s\in I_{\pm,\delta,\varepsilon}.\]
We can observe from \eqref{eq:dineq} that
\begin{equation}\label{eq:ineqs}
b_{0,0}(1)=\int_{0}^1d_-(s)\,ds\leq0,\quad b_{1,1}(1)=\int_0^1d_+(s)\,ds\geq0,
\end{equation}
so by the intermediate value theorem, there exists some $\delta_{0}\in[0,1]$ such that $b_{\delta_0,\delta_0}(1)=0$. We write $b:=b_{\delta_0,\delta_0}$ (and so we have $\alpha_v:=\alpha_{\delta_0,\delta_0}$) when $\alpha$ has more than finitely many self-intersections, when equality is achieved in \eqref{eq:vass}, or when $v(s)=|\alpha'(s)|$ for some $s\in[0,1]$, completing our construction of $\widetilde\alpha_v$ in this case. Otherwise---so, when $\alpha$ has finitely many self-intersections, \eqref{eq:vass} is a strict inequality, $v>|\alpha'|$, and the subgroup $\langle\phi_g\rangle\subset T^k$ acts freely on $\Pi^{-1}(\alpha([0,1]))$---since we guaranteed that the inequalities \eqref{eq:dineq} will be strict in this case, the inequalities \eqref{eq:ineqs} will also be strict, so we will have $\delta_0\in(0,1)$. Then, again applying the intermediate value theorem, we see that there exists some $\delta_\pm$ with $\delta_-<\delta_0<\delta_+$ such that we can consider a piecewise smooth function $\varepsilon:[\delta_-,\delta_+]\to[0,1]$ such that $b_{\delta,\varepsilon(\delta)}(1)=0$ for all $\delta\in[\delta_-,\delta_+]$. Writing $b_\delta:=b_{\delta,\varepsilon(\delta)}$ and $\widetilde\alpha_\delta:=\widetilde\alpha_{\delta,\varepsilon(\delta)}$, we now vary $\delta\in[\delta_-,\delta_+]$ to ensure that $\widetilde\alpha_{\delta}|_{[0,1)}$ will have no self-intersections and no intersections with ${\operatorname{T}}_{j\phi_g}\circ\widetilde\alpha_{\delta}|_{[0,1)}$  for $j\in\{1,\dots,(t+1)^k-1\}$.
As
\begin{equation*}\label{eq:projdown}
\Pi\circ{\operatorname{T}}_{j\phi_g}\circ\widetilde\alpha_{\delta}=\Pi\circ\widetilde\alpha_{\delta}=\alpha,
\end{equation*}
if we ever have $\widetilde\alpha_\delta(s)=\widetilde\alpha_\delta(s')$ ($s\neq s'$) or $\widetilde\alpha_\delta(s)={\operatorname{T}}_{j\phi_g}(\widetilde\alpha_{\delta}(s'))$, we must have $s,s'\in\{s_0,\dots,s_m\}$. In fact, in the latter case, we can deduce that $s\neq s'$ because $\widetilde\alpha_{\delta}(s)\neq{\operatorname{T}}_{j\phi_g}(\widetilde\alpha_\delta(s))$ since $\langle\phi_g\rangle\subset T^k$ acts freely on $\Pi^{-1}(\alpha(s))$, so this condition will always be satisfied. For any $j',j''\in\{0,\dots,m-1\}$ satisfying $j'<j''$, because the inequalities \eqref{eq:dineq} are strict, our construction of $b_\delta$ makes clear that
\[\frac{\partial b_{\delta}(s_{j'})}{\partial\delta}<\frac{\partial b_{\delta}(s_{{j''}})}{\partial\delta}.\]
Thus, since
\[\widetilde\alpha_{\delta}(s_{j'})={\operatorname{T}}_{a(s_{j'})\phi_\alpha+b_{\delta}(s_{j'})\varphi}(\widetilde\alpha(s_{j'})),\]
there will only be finitely many $\delta\in[\delta_-,\delta_+]$ such that $\widetilde\alpha_\delta(s_{j'})={\operatorname{T}}_{j\phi_g}(\widetilde\alpha_\delta(s_{j''}))$ for any $j\in\{0,\dots,(t+1)^k-1\}$. Therefore, after potential perturbation of $\delta\in[\delta_-,\delta_+]$, we may guarantee that $\widetilde\alpha_{\delta}|_{[0,1)}$ has no self-intersections and no intersections with ${\operatorname{T}}_{j\phi_g}\circ\widetilde\alpha_\delta|_{[0,1)}$ for any $j\in\{1,\dots,(t+1)^k-1\}$. We then write $b:=b_{\delta}$, completing our construction of $\widetilde\alpha_v=\widetilde\alpha_{\delta}$ and arranging that it will have no self-intersections in this case.

We have now completed the construction of the curve $\widetilde\alpha_v$ as in \eqref{eq:widetildealpha} in all cases (both when $\alpha(s)\in N_{T^k}$ for some $s\in[0,1]$, and in the case of primary interest when this is not the case). Because $a$ and $b$ were selected to be continuous (away from $s\in[0,1]$ where $\alpha(s)\in N_{T^k}$) and weakly piecewise smooth, $\widetilde\alpha_v$ will be continuous and weakly piecewise smooth. 
This, in turn, completes the construction of the curve $\gamma_{\alpha,v}$ defined using $\widetilde\alpha_v$ in \eqref{eq:biggammaconst}. We now verify that $\gamma_{\alpha,v}$ satisfies the conditions promised in the statement of the theorem. First, we can directly see from the definition of $\gamma_{\alpha,v}$ that this curve will be weakly piecewise smooth on $[0,1]$. The curve will also certainly be continuous away from the set 
\[\left\{r_j:=\frac j{(t+1)^k}\:\middle|\:j\in\{0,\dots,(t+1)^k-1\}\right\}\] 
on which $r$ and the maps $q_{j'}$ are discontinuous, where we specifically have
\begin{equation*}\label{eq:discontinuities}
\begin{gathered}
\lim_{s\to r_j^-}r(s)=1=r(r_j)+1=\lim_{s\to r_j^+}r(s)+1, \\
\lim_{s\to r_j^-}q_{j'}(s)=\frac{j-1}{(t+1)^{j'}}=q_{j'}(r_j)-\frac1{(t+1)^{j'}}=\lim_{s\to r_j^+}q_{j'}(s)-\frac1{(t+1)^{j'}}.
\end{gathered}
\end{equation*}
Recalling that we have guaranteed \eqref{eq:Tgeq} by arranging that $a(1)=1$ and $b(0)=0$ (or, when there exists $s\in[0,1]$ such that $\alpha(s)\in N_{T^k}$, by direct construction), we then have
\begin{equation*}
\begin{split}
\lim_{s\to r_j^-}\gamma_{\alpha,v}(s)&={\operatorname{T}}_{2\pi(g_1q_1(r_j),\dots,g_kq_k(r_j))}({\operatorname{T}}_{-\phi_g}(\widetilde\alpha_v(1))) \\
&={\operatorname{T}}_{2\pi(g_1q_1(r_j),\dots,g_kq_k(r_j))}(\widetilde\alpha_v(0)) \\
&=\gamma_{\alpha,v}(r_j) \\
&=\lim_{s\to r_j^+}\gamma_{\alpha,v}(s).
\end{split}
\end{equation*}
Thus, we have verified that $\gamma_{\alpha,v}$ will be continuous on all of $[0,1]$. 
Similarly, we have 
\[\gamma_{\alpha,v}(1)={\operatorname{T}}_{0}(\widetilde\alpha(0))=\widetilde\alpha(0)=\gamma_{\alpha,v}(0),\]
we can also then observe that $\gamma_{\alpha,v}$ is closed. Moreover, recalling that we arranged for \eqref{eq:vspeedeq} to be satisfied (and noting that the equation will also be satisfied when there exists $s\in[0,1]$ such that $\alpha(s)\in N_{T^k}$), we will have
\[|\gamma_{\alpha,v}'(s)|^2=|(\widetilde\alpha_v\circ r)(s)|^2=(t+1)^{2k}((v\circ r)(s))^2,\]
so the desired condition 
\[|\gamma_{\alpha,v}'|=(t+1)^kv\circ r\] 
will be satisfied. This condition also guarantees rectifiability of $\gamma_{\alpha,v}$, as we assumed $v$ is $L^1$-integrable. Certainly, we have $\Pi\circ\gamma=\alpha\circ r$, and when $\alpha$ has finitely many self-intersections, the same will be true of $\gamma_{\alpha,v}$. Additionally, recalling that $\widetilde\alpha_{\delta}|_{[0,1)}$ has no self-intersections and no intersections with ${\operatorname{T}}_{j\phi_g}\circ\widetilde\alpha_\delta|_{[0,1)}$ for any $j\in\{1,\dots,(t+1)^k-1\}$ when $\alpha$ has finitely many self-intersections, \eqref{eq:vass} is a strict inequality, $v>|\alpha'|$, and the subgroup $\langle\phi_g\rangle\subset T^k$ acts freely on $\Pi^{-1}(\alpha([0,1]))$, we can see that in this case, $\gamma_{\alpha,v}$ will be simple.

Before observing that $(\gamma_{\alpha,v},w_{\alpha,v})$ is a weighted $H_\lambda$-design curve on $M$ to complete the proof, we now briefly verify the covering radius bound in \eqref{eq:gencovradbound}. To this end, we first observe that the subgroup $\langle\phi_g\rangle$ of $T^k$ generated by $\phi_g$ will have covering radius $\rho_{\langle\phi_g\rangle}$ on $T^k$ less than that of the grid $(2\pi/(t+1))\Bbb Z^k/2\pi\Bbb Z^k$, so we have 
\begin{equation}\label{eq:phicovrad}
\rho_{\langle\phi_g\rangle}\leq\frac{\pi\sqrt k}{t+1}.
\end{equation}
Now, fix $p\in M$. There exists some $s\in[0,1]$ such that $d_N(\Pi(p),\alpha(s))\leq\rho(\alpha)$. We consider a constant-speed minimal geodesic $\alpha_p:[0,1]\to N$ with $\alpha_p(0)=\Pi(p)$ and $\alpha_p(1)=\alpha(s)$, so we have 
\begin{equation*}
|\alpha_p'|=\ell(\alpha_p)\leq\rho(\alpha).
\end{equation*}
We then consider a horizontal lift $\widetilde\alpha_p$ of $\alpha_p$ as in Lemma \ref{lem:HZ}, and arrange that $\widetilde\alpha(0)=p$. Setting $q:=\widetilde\alpha_p(1)$, we then
have from \eqref{eq:phicovrad} that 
\[\operatorname T_q^{-1}(\gamma_{\alpha,v}([0,1])\cap {\operatorname T}_q(T^k))\]
will have covering radius at most $\pi\sqrt k/(t+1)$. 
We then know that there exists some $\phi_p\in T^k$ with $|\phi_p|\leq\pi\sqrt k/(t+1)$
such that ${\operatorname T}_{\phi_p}(q)\in\gamma([0,1])$. Then,
\[\gamma_{p}:[0,1]\to M,\quad s\mapsto {\operatorname T}_{s\phi_p}(\gamma_p(s))\]
is a curve with $\gamma_p(0)=p$ and $\gamma_p(1)\in\gamma_{\alpha,v}([0,1])$, so we have
\[\inf_{s\in[0,1]}d_M(p,\gamma_{\alpha,v}(s))^2\leq\ell(\gamma_p)^2=\ell(\alpha_p)^2+\Phi^2|\phi_p|^2\leq\rho(\alpha)^2+\frac{\pi^2\Phi^2k}{(t+1)^2}\]
As $p\in M$ was arbitrary, this gives the desired upper bound for $\rho_{\gamma_{\alpha,v}}$.

We now set $\gamma:=\gamma_{\alpha,v}$ and $\phi:=\phi_g$, in accordance with the notation of Proposition \ref{pro:goalconstruction}. We have then shown that $\gamma$ is a continuous, weakly piecewise smooth, rectifiable, closed curve $[0,1]\to M$ (which also satisfies the desired condition relating on speed $\gamma'$ and that it will be simple when $\alpha$ has finitely many self-intersections, \eqref{eq:vass} is a strict inequality, $v>|\alpha'|$, and the subgroup $\langle\phi_g\rangle\subset T^k$ acts freely on $\Pi^{-1}(\alpha([0,1]))$). We can also observe that 
\begin{equation*}\label{eq:gammafibercondition}
\gamma_{\alpha,v}\left(s+\frac1{(t+1)^k}\right)={\operatorname{T}}_{\phi_g}(\gamma_{\alpha,v}(s))\quad\text{for}\quad s\in\left[1,1-\frac{1}{(t+1)^k}\right]
\end{equation*}
for $\phi_g$ is an element of $T^k$ whose $j$th entry has order $(t+1)^j$. Moreover, considering the inverse $r^{-1}(s)=s/(t+1)^k$ of $r$ defined for $s\in[0,1]$ as in the proposition statement, we have
\[\alpha=\Pi\circ\widetilde\alpha_v=\Pi\circ\gamma_{\alpha,v}\circ r^{-1}.\]
Then, we have from the proposition that $(\gamma,((w|\alpha'|)\circ r)/|\gamma'|)$ will be a weighted $H_\lambda$-design curve on $M$. As this weight function is exactly $w_{\alpha,v}$ as in \eqref{eq:req}, this completes the proof.
\end{proof}

\section{Stitching design curves}
\label{sec:proj}

Consider a two-point homogeneous space $M$ of real dimension $d$. As in Subsection \ref{sub:2point}, we take $\sigma:=1/2$ and normalize the metric of $M$ so that its diameter is $\pi$ when $M$ is a sphere, and otherwise, take $\sigma=1$ and normalize the metric of $M$ so that its diameter is $\pi/2$. This section is devoted to proving Theorem \ref{thm:caps}, which communicates a ``stitching'' construction that builds a weighted $t$-design curve $(\gamma_{X,\alpha,\rho},w_{X,\alpha,\rho})$ on $M$ from a $t$-design set $X$ on $M$ and a weighted $2\sigma t$-design curve $(\alpha,w)$ on $S^{d-1}$. This construction generalizes a construction \cite[Sections 4-6]{EhlerGrochenig23} formalized by Ehler and Gr\"ochenig in the setting of spheres. 

To aid in presenting the theorem, we fix some notation. First, taking $\mathscr A$ such that $M$ is isometric to $M_\mathscr A$ (after potential rescaling of the metric on $M$), we consider the splitting \eqref{eq:splitting} of the tangent space of $S^{d-1}$. We then write
\begin{equation}\label{eq:normproj}
|v|_{V_\mathscr A}:=|\text{proj}_{(V_\mathscr A)_\zeta}(v)|,\quad |v|_{H_\mathscr A}:=|\text{proj}_{(H_{\mathscr A})_\zeta}(v)|
\end{equation}
for $v\in T_\zeta S^{d-1}$.
Moreover, for a subset $A$ of a metric space, we define $\rho_A$ of $A$ to be the radius of the largest open ball in the metric space disjoint from $A$. If $\alpha$ is a curve in this space, we set $\rho_{\alpha}:=\rho_{\alpha([0,1])}$ (as in Section \ref{sec:specific}).

\begin{theorem}[The ``stitching'' construction]\label{thm:caps}
Consider a $t$-design set $X$ and a weighted $2\sigma t$-design curve $(\alpha,w)$ on $S^{d-1}$. Say the covering radii $\rho_X$ and $\rho_\alpha$ of $X$ and $\alpha$ satisfy 
\begin{equation}\label{eq:theoremcovradbound}
\rho_X<\frac\pi4,\quad\rho_\alpha\leq\operatorname{arcsec}\sqrt{2\cot^2\rho_X-1}.
\end{equation}
We may pick $\rho>0$ satisfying
\begin{equation}\label{eq:requation}
\operatorname{arccot}(\cot\rho_X\cos\rho_\alpha)\leq\rho\leq\frac12\operatorname{arccot}(-\cot(2\rho_X)\cos\rho_\alpha).
\end{equation}
We may then construct a weighted $t$-design curve $(\gamma_{X,\alpha,\rho},w_{X,\alpha,\rho})$ on $M$ whose weight function is given by 
\begin{equation}\label{eq:stitchweight}
w_{X,\alpha,\rho}:=\frac{(w|\alpha'|)\circ r}{|\gamma_{X,\alpha,\rho}'|}
\end{equation}
(for $r:[0,1]\to[0,1]$ some constant-slope $|X|$-to-1 piecewise linear function),
whose covering radius satisfies
\begin{equation}\label{eq:requation2}
\rho_{\gamma_{X,\alpha,\rho}}\leq \rho
\end{equation}
and whose speed satisfies
\begin{equation}\label{eq:projcurvelength}
|\gamma_{X,\alpha,\rho}'|^2=|X|^2\sin^2\rho(\cos^2\rho|\alpha'|_{V_\mathscr A}^2+|\alpha'|_{H_\mathscr A}^2)\circ r
\end{equation}
for $|\cdot|_{V_\mathscr A}$ and $|\cdot|_{H_\mathscr A}$ as in \eqref{eq:normproj}.
When $M$ is not isometric to $\Bbb{CP}^2$ and $\alpha$ has finitely many self-intersections, $\gamma_{X,\alpha,\rho}$ will have finitely many self-intersections.
\end{theorem}

\begin{remark}\label{rmk:composition}
Say $M_\mathscr A$ is isometric to some complex projective space $\Bbb{CP}$ and $\alpha$ is an unweighted $2t$-design curve on $S^{d-1}$ produced by Theorem \ref{thm:cpntheorem} from another unweighted design curve. We can see from \eqref{eq:gencovradbound} that $|\alpha'|_{V_\mathscr A}/|\alpha'|_{H_\mathscr A}$ will then be constant. 
Thus, $w_{X,\alpha,\rho}$ will be constant, so $\gamma_{X,\alpha,\rho}$ will be an unweighted $t$-design curve on $\Bbb{CP}^n$.
\end{remark}

\begin{remark}\label{rmk:differentalphas}
Theorem \ref{thm:caps} directly generalizes to a construction which builds a weighted design curve on $M$ from a weighted design set on $M$ and a weighted design curve on $S^{d-1}$. Additionally, it is trivial to generalize the theorem to one which builds a $t$-design curve using different $\sigma t$-design curves $\alpha_x$ associated to each point $x\in X$. We avoid presenting the theorem in these more general forms to limit unnecessary notation. 
\end{remark}

We discuss how geodesic spheres about $t$-design sets in two-point homogeneous spaces $M$ exactly average all degree at most $t$ polynomials on these spaces in Subsection \ref{sub:caps}. We then discuss how a weighted $t$-design curve on $S^{d-1}$ ($d$ the degree of $M$) will give rise to a weighted $t$-design curve on such a geodesic sphere when placed on this sphere appropriately in Subsection \ref{sub:desgcurvsphereproj}. We then discuss facts about the geometry of these geodesic spheres which will be useful in the ``stitching'' construction of Theorem \ref{thm:caps} in Subsection \ref{sub:projgeom}. And finally, we actually implement this construction---building the desired curve $\gamma_{X,\alpha,\rho}$ by stitching together $2\sigma t$-design curves on geodesic spheres about a $t$-design set $X$ on $M$---in Subsection \ref{sub:placing}.

\subsection{Geodesic spheres centered at design sets}
\label{sub:caps}

Consider a compact two-point homogeneous space $M$ (which we equip with the unit-normalization $\mu$ of its Riemannian measure) alongside some $p\in M$ and $\rho\in(0,\pi/2)$. We denote by
\begin{equation}\label{eq:projspheredef}
S_\rho(p):=\{q\in M\:|\:d_M(p,q)=\rho\}
\end{equation}
the sphere of radius $\rho$ about $p$ in $M$ with respect to the distance function $d_M$ on $M$ defined in Subsection \ref{sub:2point}. We now prove Lemma \ref{lem:caps}, which states that the integrals of a polynomial $f\in P_t(M)$ over such spheres of fixed radius centered at the points of a $t$-design set on $M$ sum to the average value of this polynomial on $M$ (generalizing an observation \cite[Lemma 4.2]{EhlerGrochenig23} of Ehler and Gr\"ochenig in the spherical setting):

\begin{lemma}\label{lem:caps}
Consider a compact two-point homogeneous space $M$ (which we equip with the unit-normalization $\mu$ of its Riemannian measure) alongside a $t$-design set $X$ on $M$ for some $t\in\Bbb N$ and any $\rho\in(0,\pi/2)$. We have 
\[\frac1{|X|}\sum_{x\in X}\int_{S_\rho(x)}f\,d\sigma=\int_{M}f\,d\mu_M\]
for all $f\in P_t(M)$, where $\sigma$ is the uniform spherical measure on $S_\rho(x)$ normalized so that $\sigma(S_\rho(x))=1$ for $x\in X$.
\end{lemma}

Recall that, for any $t\in\Bbb N$ and $\lambda$ as in Table \ref{tab:PH}, we have $P_t(M)=H_\lambda(M)$, with $H_\lambda(M)$ as in Subsection \ref{sub:torus}. To show Lemma \ref{lem:caps}, we first formalize Lemma \ref{lem:proj4.2}:

\begin{lemma}\label{lem:proj4.2}
For a compact two-point homogeneous space $M$ (whose measure $\mu$ we normalize to have volume 1), there exist constants $c_{M,l,\rho}\in\Bbb R$ depending only on $M$, $l\in[0,\infty)$, and $\rho\in(0,\pi/2)$ such that for any $f\in H_{=l}(M)$
and $p\in M$,
\begin{equation*}\label{eq:projLem4.2}
\int_{S_\rho(p)}f\,d\sigma=c_{M,l,\rho}f(p).
\end{equation*}
\end{lemma}

In turn, to show Lemma \ref{lem:proj4.2}, we apply Theorem \ref{thm:Austin}, which communicates a result \cite[Theorem 2.3]{Anderson...23} of Anderson, Dostert, Grabner, Matzke, and Stepaniuk.

\begin{theorem}[Theorem 2.3 in work \cite{Anderson...23} of Anderson, Dostert, Grabner, Matzke, and Stepaniuk]\label{thm:Austin}
Consider a compact two-point homogeneous space $M$ (whose measure $\mu$ we normalize to have volume 1) and fix some $p\in M$ and $s\in\Bbb N$. There exists a function $C_{M,l}:[-1,1]\to\Bbb R$ satisfying $C_{M,l}(0)\neq0$ such that the elements of $H_{=l}(M)$ which can be written as a function of $p'\mapsto d_M(p,p')$ are exactly the constant multiples of $p'\mapsto C_{M,l}(d_M(p,p'))$.
\end{theorem}

\begin{proof}[Proof of Lemma \ref{lem:proj4.2}]
With notation as in the lemma statement, we denote by $\text{Isom}(M)_p$ the isometries of $(M,g)$ fixing $p$ and equip this Lie group with its Haar measure $\mu_p$ (which we normalize so that $\mu_p(\text{Isom}(M)_p)=1$). For any $p'\in M$, applying that pullback by any isometry always commutes with the Laplace-Beltrami operator, we have
\begin{equation*}
\begin{split}
(\Delta({\operatorname{I}}_pf))(p')&=\int_{\text{Isom}(M)_p}(\Delta(\phi^*f))(p')\,d\mu_p(\phi) \\
&=\int_{\text{Isom}(M)_p}(\phi^*(lf))(p')\,d\mu_p(\phi) \\
&=l({\operatorname{I}}_pf)(p'),
\end{split}
\end{equation*}
so ${\operatorname{I}}_pf$ is exactly an element of $H_{=l}(M)$ which can be written as a function of $p'\mapsto d_M(p,p')$. Therefore, from Theorem \ref{thm:Austin}, there exists some constant $c_f$ such that $({\operatorname{I}}_pf)(p')=c_fC_{M,l}(d_M(p,p'))$.
Now, writing $r:=d_M(p,p')$, the map 
\[\Psi:\text{Isom}(M)_p\to S_\rho(p),\quad \phi\mapsto \phi(p')\]  
will then be surjective and satisfy $\Psi_*\mu=\sigma$
. We define an operator ${\operatorname{I}}_p$ by
\[({\operatorname{I}}_pf)(p'):=\int_{\operatorname{Isom}(M)_p}(\phi^*f)(p')\,d\mu_p(\phi),\]
so changing coordinates by $\Psi$, we have 
\[\int_{S_\rho(p)}f\,d\sigma=({\operatorname{I}}_pf)(p')=c_fC_{M,l}(\rho).\]
Now, taking $p'=p$, we have
\[f(p)=c_fC_{M,l}(0),\]
so since we know $C_{M,l}(0)\neq0$, we have
\[\int_{S_\rho(p)}f\,d\sigma=\frac{C_{M,l}(\rho)}{C_{M,l}(0)}f(p).\]
Setting $c_{M,l,\rho}:=C_{M,l}(r)/C_{M,l}(0)$ then completes the proof.
\end{proof}

Having verified Lemma \ref{lem:proj4.2}, we are now ready to prove Lemma \ref{lem:caps}.

\begin{proof}[Proof of Lemma \ref{lem:caps}]
With notation in the lemma statement, consider $f\in P_t(M)$. Taking $\lambda$ as in Table \ref{tab:PH}, by the definition \eqref{eq:HM} of $H_\lambda(M)$, there exist $f_l\in H_{=l}(M)$ such that $f=f_0+\cdots+f_{\lambda}$. Then, Lemma \ref{lem:proj4.2} shows that
\[\frac1{|X|}\sum_{x\in X}\int_{S_\rho(x)}f_l\,d\sigma=\frac1{|X|}\sum_{x\in X}c_{M,l,\rho}f_l(x)=c_{M,l,\rho}\int_{M}f_l\,d\mu_M,\]
which vanishes whenever $l>0$ by the divergence theorem. Observing that $c_{M,0,\rho}=1$ and applying the divergence theorem, we therefore have
\[\frac1{|X|}\sum_{x\in X}\int_{S_\rho(x)}f\,d\sigma=\int_M f_0\,d\mu_M=\int_M f\,d\mu,\]
completing the proof.
\end{proof}

\subsection{Design curves on geodesic spheres}
\label{sub:desgcurvsphereproj}

Consider a two-point homogeneous space $M$ of real dimension $d$. As in Subsection \ref{sub:2point}, we have that $M$ is isometric to $M_\mathscr A$ for some $\mathscr A$ (after rescaling the metric of $M$); we assume simply that $M=M_\mathscr A$. We consider the constant $\sigma:=\sigma_\mathscr A\in\{1/2,1\}$, so we may take $\sigma=1/2$ if $M$ is a sphere and $\sigma=1$ if $M$ is a projective space. We also take $d\in\Bbb N_+$ to be the real dimension of $M$ and consider any $p\in M$, $r\in(0,\pi/2)$, and $S_\rho(p)$ as in \eqref{eq:projspheredef}. Denoting by $E_{1,1}$ the element of $M$ whose only nonzero entry is a 1 in the first row and column, we consider the map
\begin{equation}\label{eq:capdiff}
\begin{gathered}
\Phi_{\rho}:S^{d-1}\to S_\rho(E_{1,1}),\quad 
\zeta\mapsto E_{1,1}c_\rho^2+A_\zeta c_\rho s_\rho+(A_\zeta\circ A_\zeta-E_{1,1})s_\rho^2,
\end{gathered}
\end{equation}
where we set
\[c_\rho:=\cos(\sigma r),\quad s_\rho:=\sin(\sigma r),\quad A_\zeta:=\begin{bmatrix}
0 & \zeta^* \\
\zeta & 0
\end{bmatrix}\in\mathscr A\]
(so, we have
\begin{equation}\label{eq:Acompeq}
A_\zeta\circ A_\zeta=\begin{bmatrix}
1 & 0 \\
0 & 1
\end{bmatrix}\quad\text{or}\quad
A_\zeta\circ A_\zeta=\begin{bmatrix}
1 & 0 \\
0 & \zeta\zeta^*
\end{bmatrix},
\end{equation}
depending on whether $\sigma=1/2$ or $\sigma=1$).
We then define
\[\Phi_{p,\rho}:=\phi_p\circ\Phi_{\rho}:S^{d-1}\to S_\rho(p)\] for any isometry $\phi_{p}:M\to M$ satisfying $\phi_p(E_{1,1})=p$. We can observe that $\Phi_{\rho}$ is a well-defined bijection
,
showing because $\phi_p$ is an isometry that $\Phi_{p,\rho}$ will be a well-defined bijection (and, in fact, a diffeomorphism) as well. In this subsection, we prove Lemma \ref{lem:projspheredesg}, generalizing an observation \cite[Lemma 6.5]{EhlerGrochenig23} of Ehler and Gr\"ochenig in the spherical setting:

\begin{lemma}\label{lem:projspheredesg}
Consider a two-point homogeneous space $M$  alongside any $p\in M$ and $r\in(0,\pi/2)$. For $(\alpha,w)$ a weighted $2\sigma t$-design curve on $S^{d-1}$, setting 
\begin{equation*}\label{eq:alphaweight}
\alpha_{p,\rho}:=\Phi_{p,\rho}\circ\alpha,\quad w_{p,\rho}:=\frac{w|\alpha'|}{|\alpha_{p,\rho}'|},
\end{equation*}
we have 
\[\int_0^1f(\alpha_{p,\rho}(s))w_{p,\rho}(s)|\alpha_{p,\rho}'(s)|\,ds=\int_{S_\rho(p)}f\,d\sigma\]
for all $f\in P_t(M)$.
\end{lemma}

\begin{proof}
Fix any $f\in P_t(M)$, so there exists some $F\in P_t(\mathscr A)$ such that $f=F|_M$. Since $\phi_p$ is an isometry of $M$, 
we can extend $\phi_p$ to an isometry $\Phi_p:\mathscr A\to\mathscr A$ of the real vector space underlying $\mathscr A$. Then, we have $G:=F\circ\Phi_p\in P_t(\mathscr A)$, so setting $g:=G|_M$, we have $f\circ \phi_p=g\in P_{t}(M)$. Noting that the entries of the maps
\[\zeta\mapsto A_\zeta,\quad\zeta\mapsto A_\zeta\circ A_\zeta\]
are each polynomials of degree at most $2\sigma$, we can observe that 
\[\Phi_{p,\rho}^*f=\Phi_\rho^*g\in P_{2\sigma t}(S^{d-1}).\]
Moreover
, we have $(\Phi_{p,\rho})_*\sigma=\sigma$.
Therefore, we have that
\begin{equation*}
\begin{split}
\int_0^1f(\alpha_{p,\rho}(s))w_{p,\rho}(s)|\alpha_{p,\rho}'(s)|\,ds&=\int_{0}^1f(\alpha_{p,\rho})w(s)|\alpha'(s)|\,ds \\
&=\int_0^1(\Phi_{p,\rho}^*f)(\alpha(s))w(s)|\alpha'(s)|\,ds \\
&=\int_{S^{d-1}}\Phi_{p,\rho}^*f\,d\sigma \\
&=\int_{S_\rho(p)}f\,d\sigma,
\end{split}
\end{equation*}
completing the proof.
\end{proof}

\subsection{Geometry of geodesic spheres}
\label{sub:projgeom}

In this subsection, we explore the geometry of geodesic spheres in two-point homogeneous spaces. Lemma \ref{lem:projlength} describes how the geometry of these spheres interacts with the splitting \eqref{eq:splitting}, and provides the basis for the identity \eqref{eq:projcurvelength}. Lemmas \ref{lem:capsint} and \ref{lem:radius} are then essential in guaranteeing that the construction of Theorem \ref{thm:caps} is possible. Specifically, in the construction of Theorem \ref{thm:caps}, we ``stitch together'' weighted $2\sigma t$-design curves on ``adjacent'' geodesic spheres about some $t$-design set in $M$ to produce a single $t$-design curve on $M$. Lemmas \ref{lem:capsint} and \ref{lem:radius} allow us to guarantee (using the covering radius bound \eqref{eq:theoremcovradbound}) that each such weighted $t$-design curve must intersect each of these adjacent geodesic spheres, making this stitching construction possible. This serves a similar role to a lemma \cite[Lemma 6.4]{EhlerGrochenig23} in the construction \cite[Sections 4-6]{EhlerGrochenig23} of Ehler and Gr\"ochenig we generalize.

\begin{lemma}\label{lem:projlength}
For any compact two-point homogeneous space $M$ and any $p\in M$, $r\in(0,\pi/2)$, $\zeta\in S^{d-1}$, and $v\in T_\zeta S^{d-1}$, we have 
\begin{equation}\label{eq:dPhi}
|(d\Phi_{p,\rho})_\zeta(v)|^2=(|v|_{V_\mathscr A}^2\cos^2\rho+|v|_{H_\mathscr A}^2)\sin^2\rho
\end{equation}
for $|\cdot|_{V_\mathscr A}$ and $|\cdot|_{H_\mathscr A}$ as in \eqref{eq:normproj}.
\end{lemma}

\begin{proof}
Fixing notation as in the lemma statement, we have $\Phi_{p,\rho}=\phi_p\circ \Phi_\rho$, where $\phi_p$ is an isometry. Therefore, 
\[|(d\Phi_{p,\rho})_\zeta(v)|=|(d\Phi_\rho)_\zeta(v)|,\]
so we need only show \eqref{eq:dPhi} for $p=E_{1,1}$. 
When $\sigma:=\sigma_\mathscr A=1/2$ (so, $M$ is a sphere), \eqref{eq:characterization} shows that we must prove 
\[|(d\Phi_{\rho})_\zeta(h)|^2=|h|_{V_\mathscr A}^2\sin^2\rho\] 
for all $h\in T_\zeta S^{d-1}$. In this case, $A_\zeta\circ A_\zeta$ is constant in $\zeta$, so the only non-constant term of $\Phi_\rho$ is 
\[A_\zeta\cos\left(\frac r2\right)\sin\left(\frac r2\right)=\frac12\begin{bmatrix}
0 & \zeta^* \\
\zeta & 0
\end{bmatrix}\sin\rho.\] 
This directly gives the desired result. We now assume $\sigma=1$ (so, $M$ is a projective space), so once again appealing to \eqref{eq:characterization}, we have
\[(d\Phi_{p,\rho})_\zeta(v)=\begin{bmatrix}
0 & v^*\cos\rho\sin\rho \\
v\cos\rho\sin\rho & 0
\end{bmatrix}+\begin{bmatrix}
0 & 0 \\
0 & v\zeta^*+\zeta v^*\sin^2\rho
\end{bmatrix}.\]
We therefore have
\[|(d\Phi_{p,\rho})_\zeta(v)|^2=|v|^2\cos^2\rho\sin^2\rho+|v|^2_{H_\mathscr A}\sin^4\rho=(|v|_{V_\mathscr A}^2\cos^2\rho+|v|_{H_\mathscr A}^2)\sin^2\rho,\]
exactly as desired.
\end{proof}

We now prove Lemma \ref{lem:capsint}. To present the lemma, in analogy with our definition of geodesic spheres on $M$, we say $B_\rho(p)$ is the open geodesic ball of radius $\rho$ about $p\in M$ with respect to the distance function $d_M$ on $M$ defined in Subsection \ref{sub:2point}, and say $\overline{B_\rho(p)}$ is the corresponding closed ball.

\begin{lemma}\label{lem:capsint}
Consider a compact two-point homogeneous space $M$. We pick any $p,p'\in M$ with $\delta:=d_M(p,p')\in(0,\pi/2)$ alongside $\rho\in(\delta/2,(\pi-\delta)/2)$ and 
\begin{equation}\label{eq:rho01}
\rho_-:=\arccos\left(-\cot(2\rho)\tan \delta\right),\quad\rho_+:=\arccos\left(\cot\rho\tan(\delta/2)\right).
\end{equation}
The sets 
\[\Phi_{p,\rho}^{-1}(S_\rho(p)\setminus(S_\rho(p)\cap\overline{B_\rho(p'))}),\quad \Phi_{p,\rho}^{-1}(S_\rho(p)\cap \overline{B_\rho(p')})\]
contain geodesic balls of radii $\rho_-$ and $\rho_+$ respectively.
\end{lemma}

\begin{proof}
Take notation as in the lemma statement, and denote by $d$ the real dimension of $M$. By two-point homogeneity, without loss of generality, we may assume $p=E_{1,1}$ and $p'=\Phi_\delta(e_1)$. 
Denoting by $E_{2,2}$ the element of $M$ whose only nonzero entry is a 1 in the second row and column, we can see from \eqref{eq:Acompeq} that $A_{e_1}\circ A_{e_1}=E_{1,1}+E_{2,2}$, so it will be the case that
\[p'=\Phi_{\delta}(e_1)=E_{1,1}c_\delta^2+A_{e_1}c_\delta s_\delta+E_{2,2}s_\delta^2.\]
With $\rho_\pm>$ as in \eqref{eq:rho01}, we consider the ball $B_\pm:=B_{\rho_\pm}(\pm e_1)$ of radius $\rho_\pm$ about $\pm e_1$ in $S^{d-1}$ (with respect to the metric $d_{S^{d-1}}$ on $S^{d-1}$ as in \eqref{eq:spheremetric}), so $\Phi_{\rho}(B_\pm)$ will be a ball of radius $\rho_\pm$ in $S_\rho(p)$. Considering the function
\[d_{p'}:S^{d-1}\to\Bbb R,\quad\zeta\mapsto d_M(\Phi_{\rho}(\zeta),p')=\frac1\sigma\arccos\sqrt{\Re(\text{tr}(\Phi_{\rho}(\zeta)\circ p'))},\]
we then have
\[\Phi_\rho(\pm e_1)=E_{1,1}c_\rho^2\pm A_{e_1}c_\rho s_\rho+E_{2,2}s_\rho^2.\]
We can directly compute from the definition of the multiplication $\circ$ in Subsection \ref{sub:2point} that
\begin{gather*}
E_{1,1}\circ E_{1,1}=E_{1,1},\quad E_{2,2}\circ E_{2,2}=E_{2,2},\quad E_{1,1}\circ E_{2,2}=0 \\
E_{1,1}\circ A_{e_1}=E_{2,2}\circ A_{e_1}=\frac12 A_{e_1},
\end{gather*}
so we have
\[\Phi_\rho(\pm e_1)\cdot p'=(c_\rho^2c_d^2\pm c_\rho c_ds_\rho s_d)E_{1,1}+\frac12(c_ds_d\pm c_\rho s_\rho)A_{e_1}+(s_\rho^2s_d^2\pm c_\rho c_ds_\rho s_d)E_{2,2}.\]
Thus, we can compute
\[\Re(\text{tr}(\Phi_\rho(\pm e_1)\cdot p'))=c_\rho^2c_d^2+s_\rho^2s_d^2\pm 2c_\rho c_ds_\rho s_d=(c_\rho c_d-s_\rho s_d)^2=\cos^2(\sigma(r\mp d)),\]
giving us 
\[d_{p'}(\pm e_1)=\frac1\sigma\arccos|\cos(\sigma(r\mp d))|=\min\left(|r\mp d|,\frac\pi\sigma-|r\mp d|\right).\]
Thus, by our assumption that $r\in(\delta/2,(\pi-\delta)/2)$, we have
\[d_{p'}(e_1)\leq|r-d|<r<r+d\leq d_{p'}(-e_1).\]
Then, if we have 
\begin{equation}\label{eq:doesntint}
B_\pm\cap d_{p'}^{-1}(\rho)=\emptyset,
\end{equation}
it will be the case that $d_{p'}(B_-)\in(-\infty,r)$ and $d_{p'}(B_+)\in(r,\infty)$, and $\Phi_{\rho}(B_-)$ and $\Phi_{\rho}(B_+)$ will be geodesic balls as desired in the lemma statement. Thus, we may now complete the proof by verifying \eqref{eq:doesntint}.

First, say $\sigma=1/2$, so $M$ is a sphere. Fixing $\zeta\in d_{p'}^{-1}(\rho)$, we have
\begin{equation*}
\begin{split}
c_\rho^2&=\Re(\text{tr}(\Phi_{\rho}(\zeta)\circ p'))=c_\rho^2c_\delta^2+2\zeta_1c_\rho c_\delta s_\rho s_\delta+s^2_\rho s^2_\delta.
\end{split}
\end{equation*}
Therefore, we have
\[\zeta_1=\frac12(c_\rho c_\delta^{-1}s_\rho^{-1}s_\delta^{-1}-c_\rho c_\delta s_\rho^{-1}s_\delta^{-1}-c_\rho^{-1}c_\delta^{-1}s_\rho s_\delta).\]
Now, we can compute that
\[\cot\rho\tan(\delta/2)=\frac12(c_\rho s_\rho^{-1}-c_\rho^{-1}s_\rho)(c_\delta^{-1}s_\delta^{-1}-c_{\delta}s_\delta^{-1})\]
In fact, we can observe that the right-hand sides of these two equations are equal, so we have
\begin{equation}\label{eq:thesphereeq}
\zeta_1=\cot\rho\tan(\delta/2)=\cos\rho_+.
\end{equation}

Now, say $\sigma=1$, so $M$ is a projective space.
Fixing $\zeta\in d_{p'}^{-1}(\rho)$, we have
\begin{equation*}
\begin{split}
\cos^2\rho&=\Re(\text{tr}(\Phi_{\rho}(\zeta)\circ p')) \\
&=\cos^2\rho\cos^2\delta+2\Re(\zeta_1)\cos\rho\cos \delta\sin\rho\sin \delta+|\zeta_1|^2\sin^2\rho\sin^2\delta.
\end{split}
\end{equation*}
Observing since $r,d\in(0,\pi/2)$ that $\sin\rho,\sin d\neq0$, we then have
\begin{equation}\label{eq:cotrcscd}
\cot^2\rho\csc^2d=\cot^2\rho\cot^2d+2\Re(\zeta_1)\cot\rho\cot\delta+\Re(\zeta_1)^2+\Im(\zeta_1)^2.
\end{equation}
Now, because $\zeta\in S^{d-1}$, we have
\begin{equation}\label{eq:zetabound}
0\leq\Im(\zeta_1)^2\leq1-\Re(\zeta_1)^2.
\end{equation}
Applying the left-hand inequality of \eqref{eq:zetabound} to \eqref{eq:cotrcscd}, we get 
\[\cot^2\rho\csc^2d\geq (\cot\rho\cot\delta+\Re(\zeta_1))^2,\]
so we have
\begin{equation}\label{eq:leftbound}
\Re(\zeta_1)\leq\cot\rho(\csc\delta -\cot\delta)=\cot\rho\tan(\delta/2)=\cos\rho_+.
\end{equation}
Alternately, applying the right-hand inequality of \eqref{eq:zetabound} to \eqref{eq:cotrcscd}, we get
\[\cot^2\rho\csc^2d\leq \cot^2\rho\cot^2d+2\Re(\zeta_1)\cot\rho\cot\delta+1\]
and thus
\begin{equation}\label{eq:rightbound}
\begin{split}
-\Re(\zeta_1)&\leq \frac12(\tan\rho\tan\delta+\cot\rho\cot\delta-\cot\rho\csc\delta\sec\delta) \\
&=\frac12(\tan\rho-\cot\rho)\tan\delta \\
&=-\cot(2\rho)\tan\delta \\
&=\cos\rho_-.
\end{split}
\end{equation}

Combining \eqref{eq:thesphereeq} with \eqref{eq:rightbound} and \eqref{eq:leftbound}, we have 
\[\cos(d_{S^{d-1}}(\pm e_1,\zeta))=\langle\pm e_1,\zeta\rangle_{\Bbb R}=\pm\Re(\zeta_1)\leq\cos\rho_\pm\]
As $\arccos$ is monotone decreasing, we therefore have
\[d_{S^{d-1}}(\pm e_1,\zeta)\geq\rho_\pm,\]
so $\zeta\not\in B_\pm$. Thus, \eqref{eq:doesntint} is satisfied, and the proof is complete.
\end{proof}

We now prove a lemma which verifies that, for $X$, $\alpha$, and $r$ as in the statement of Theorem \ref{thm:caps}, the covering radius of $\rho_\alpha$ will be less than at least one of $\rho_-$ and $\rho_+$. In light of Lemma \ref{lem:capsint}, this means that for any $x'\in X$ and any $x\in X$ with $d(x,x')\leq2\rho_X$, there will be some $s'\in[0,1]$ such that 
\[\alpha(s')\in\Phi_{x',\rho}^{-1}(S_\rho(x)\cap S_\rho(x')),\]
and thus that $(\Phi_{x',\rho}\circ\alpha)(s')\in S_\rho(x')$.

\begin{lemma}\label{lem:radius}
With $\rho_X,\rho_\alpha$ as in \eqref{eq:theoremcovradbound}, there exists some $\rho$ as in \eqref{eq:requation}. For any such $\rho$, with $\rho_-,\rho_+$ as in \eqref{eq:rho01} for any $\delta\in(0,2\rho_X]$, we have $\rho_\alpha\leq\min(\rho_-,\rho_+)$.
\end{lemma}

\begin{proof}
With notation as in the lemma statement, the condition $\rho_\alpha\leq\rho_+$ is equivalent to 
\[\cos\rho_\alpha\geq\cot\rho\tan(\delta/2),\]
which is in turn equivalent to
\[\rho\geq\operatorname{arccot}(\cot(\delta/2)\cos\rho_\alpha).\]
In fact, this holds because of our assumption that $\delta\in(0,2\rho_X]$. Thus, we need only show that $\rho_\alpha\leq\rho_-$. Again using that $\delta\in(0,2\rho_X]$, we see that this will be true if
\begin{equation}\label{eq:trigequivto}
\cos\rho_\alpha\geq-\cot(2\rho)\tan(2\rho_X).
\end{equation}
In fact, this is the right-hand inequality of \eqref{eq:requation}. It now remains only to show that some $\rho$ as in \eqref{eq:requation} exists. To this end, for the remainder of the proof, we assume the left-hand inequality of \eqref{eq:requation} holds, and show the right-hand inequality must as well.
We then have
\begin{equation*}
\begin{split}
-\cot(2\rho)&=\frac12\left(\frac1{\cot\rho}-\cot\rho\right) \\
&=\frac12(\tan\rho_X\sec\rho_\alpha-\cot\rho_X\cos\rho_\alpha)
\end{split}
\end{equation*}
and that
\begin{equation*}
\begin{split}
\tan(2\rho_X)=\frac2{\cot\rho_X-\tan\rho_X},
\end{split}
\end{equation*}
so we have 
\[-\cot(2\rho)\tan(2\rho_X)=\frac{\sec\rho_\alpha}{\cot^2\rho_X-1}+\frac{\cos\rho_\alpha}{\tan^2\rho_X-1}.\]
Thus, \eqref{eq:trigequivto} is equivalent to
\[\rho_\alpha\leq\operatorname{arcsec}\sqrt{(\cot^2\rho_X-1)\left(1-\frac1{\tan^2\rho_X-1}\right)}.\]
In fact, this is equivalent to our assumption \eqref{eq:theoremcovradbound} because we can compute that
\begin{equation*}
\begin{split}
(\cot^2\rho_X-1)\left(1-\frac1{\tan^2\rho_X-1}\right)&=(\cot^2\rho_X-1)\left(1+\frac{\cot^2\rho_X}{\cot^2\rho_X-1}\right) \\
&=2\cot^2\rho_X-1,
\end{split}
\end{equation*}
so the proof is complete.
\end{proof}

\subsection{The ``stitching'' construction}
\label{sub:placing}

In this subsection, we prove Theorem \ref{thm:caps} by detailing the construction of the theorem and showing that the constructed curve will be a $t$-design curve. This construction follows similarly to the analogous construction formalized by Ehler and Gr\"ochenig \cite[Sections 4-6]{EhlerGrochenig23} in the spherical setting.

\begin{proof}[Proof of Theorem \ref{thm:caps}] 
Consider notation as in the theorem alongside the distance function denoted by $d_{M}$ on $M$ as in \eqref{eq:Mdistfunc}. 
For each $x\in X$, we then consider the sphere $S_\rho(x)$ of radius $r$ about $x$ in $M$. Because Lemma \ref{lem:radius} shows that $r\geq\rho_X$, we have that the union $\bigcup_{x\in X}S_\rho(x)$ is connected. Denote by $\mathfrak T$ a minimum spanning tree (which may be constructed using any of a number of simple algorithms \cite{Milkova07}) for the connected graph which has vertices the elements of $X$ and which satisfies that any two vertices $x$ and $ x'$ are connected by an edge of weight $d_M(x, x')$ exactly when $S_\rho(x)\cap S_\rho( x')\neq\emptyset$. We write 
\[\alpha_x:=\phi_x\circ\Phi_\rho\circ \varphi_x\circ \alpha\]
for the map $\Phi_\rho:S^{d-1}\to S_\rho(E_{1,1})$ as in \eqref{eq:capdiff}, an isometry $\phi_x:M\to M$ with $\phi_x(E_{1,1})=x$, and a rotation $\varphi_x:S^{d-1}\to S^{d-1}$ fixing $\alpha(0)$.  We now inductively choose $\phi_x$ and $\varphi_x$ to produce the curve $\gamma_{X,\alpha,\rho}:[0,1]\to M$ of interest in the theorem.

Denote by $x_0$ the root of $\mathfrak T$. For a subtree $\mathfrak T'$ of $\mathfrak T$ with root $x_0$, assume we have chosen $\phi_x$ and $\varphi_x$ for $x$ the vertices of $\mathfrak T'$ such that we may construct a continuous piecewise smooth closed curve $\gamma_{\mathfrak T'}:[0,1]\to M$ with finitely many self-intersections whose image is exactly the union of the images of $\alpha_x$ for $x$ the vertices of $\mathfrak T'$. Consider a descendant $x'$ of some vertex $x$ of $\mathfrak T'$ which is not itself a vertex of $\mathfrak T'$. As 
\[\alpha_x([0,1])\subset\Gamma':=(\gamma_{\mathfrak T'}([0,1]))\cap S_\rho(x),\]
we can see that the subset $\Phi_{x,\rho}^{-1}(\Gamma')\subset S^{d-1}$ has covering radius at most $\rho_\alpha$. Therefore, Lemmas \ref{lem:capsint} and \ref{lem:radius} can be combined with the intermediate value theorem to show that $\Gamma'\cap S_\rho(x')$ is nonempty, so there exists some $s'\in[0,1]$ such that $\gamma_{\mathfrak T'}(s')\in S_\rho(x')$. By two-point homogeneity, we may then consider an isometry $\phi_{x'}:M\to M$ such that $\phi_{x'}(E_{1,1})=x'$ and $\phi_{x'}(\Phi_\rho(\alpha(0)))=\gamma_{\mathfrak T'}(s')$. It will then certainly be the case that $\Gamma'\cap\alpha_{x'}([0,1])$ will be finite for a generic choice of rotation $\varphi_{x'}:S^{d-1}\to S^{d-1}$ fixing $\alpha(0)$ whenever $\alpha$ has finitely many self-intersections. We apply such a rotation whenever $M$ is not isometric to $\Bbb{CP}^2$, in which case we may observe from the classification of two-point homogeneous spaces presented in Subsection \ref{sub:2point} that we may take this rotation to preserve the decomposition \eqref{eq:splitting}. Note that we could still perform such a procedure to guarantee that $\gamma_{X,\alpha,\rho}$ has finitely many self-intersections when $\alpha$ does and $M\cong\Bbb{CP}^n$, but at the cost of the identity \eqref{eq:projcurvelength}.
Then, denoting by $\mathfrak T''$ the subtree of $\mathfrak T$ consisting of $\mathfrak T'$ alongside the vertex $x'$ and the edge connecting $x$ to $x'$, we consider the concatenation $\gamma_{\mathfrak T''}$ of the curves $\gamma_{\mathfrak T'}|_{[0,s']}$, $\alpha_{x'}$, and $\gamma_{\mathfrak T'}|_{[s',1]}$. The result of applying induction is then a curve $\gamma_{\mathfrak T}:[0,|X|]\to M$, which we reparameterize by the map $s\mapsto|X|s$ to produce the desired curve $\gamma_{X,\alpha,\rho}(s):=\gamma_\mathfrak T(|X|s)$. For any $p\in M$, there will be some $x\in X$ such that $d_{M}(p,x)\leq\rho_X$, and Lemmas \ref{lem:capsint} and \ref{lem:radius} then show that $\alpha_x([0,1])\cap S_\rho(p)$ will be nonempty. Thus, the covering radius $\rho_{\gamma_{X,\alpha,\rho}}$ of $\gamma_{X,\alpha,\rho}$ will be at most $\rho$, as claimed in \eqref{eq:requation2}. Moreover, considering a decomposition $[0,1]=\cup_{x\in X}I_x$ such that $\gamma_{X,\alpha,\rho}(I_x)=\alpha_x([0,1])$ (so, we have $|I_x|=1/|X|$) alongside the function $r:[0,1]\to[0,1]$ which restricts on each interval $I_x$ to the unique constant-slope bijection $I_x\to[0,1]$, we can observe from Lemma \ref{lem:projlength} that $\gamma_{X,\alpha,\rho}$ will have speed as in \eqref{eq:projcurvelength}.

We now show that $\gamma_{X,\alpha,\rho}$ is a $t$-design curve on $M$ to complete the proof. 
Fixing any $f\in P_t(M)$, applying \eqref{eq:stitchweight}, a change of variables by the map $r|_{I_x}$, Lemma \ref{lem:projspheredesg}, and Lemma \ref{lem:caps}, we have
\begin{equation*}
\begin{split}
\int_{0}^1f(\gamma_{X,\alpha,\rho}(s))w_{X,\alpha,\rho}(s)|\gamma'_{X,\alpha,\rho}(s)|\,ds &= \int_0^1f(\gamma_{X,\alpha,\rho}(s))((w|\alpha'|)\circ r)(s)\,ds \\
&=\sum_{x\in X}\int_{I_x}f(\gamma_{X,\alpha,\rho}(s))((w|\alpha'|)\circ r)(s)\,ds \\
&=\frac1{|X|}\sum_{x\in X}\int_0^1f(\alpha_x(s))w(s)|\alpha'(s)|\,ds \\
&=\frac1{|X|}\sum_{x\in X}\int_{S_\rho(x)}f\,d\sigma \\
&=\int_Mf\,d\sigma.
\end{split}
\end{equation*}
This completes our verification that $(\gamma_{X,\alpha,\rho},w_{X,\alpha,\rho})$ is a weighted $t$-design curve on $M$, completing the proof.
\end{proof}

\section{Asymptotics from lifting and stitching}
\label{sec:asymp}

In this section, we combine Theorems \ref{thm:cpntheorem} and \ref{thm:caps} with known results (presented as Proposition \ref{pro:CPnasymp}) about the asymptotics of $t$-design sets on two-point homogeneous spaces to produce our proof of Theorem \ref{thm:maintheorem}. We present preliminaries concerning asymptotics that will be needed in the proof in Subsection \ref{sub:asympprelims}, then execute the proof in Subsection \ref{sub:asympproof}.

\subsection{Asymptotics preliminaries}
\label{sub:asympprelims}

To begin, we first review known results. To this end, recall the definition of the covering radius $\rho_A$ of a subset $A$ of a measure space $(M,d_M)$ presented at the start of Section \ref{sec:proj}. For sequences $(c_t)_{t=1}^\infty$ and $(c_t')_{t=1}^\infty$ of real numbers, we say $c_t\asymp c_t'$ as $t\to\infty$ if $c_t/c_{t'}$ is bounded away from 0 and $\infty$ as $t\to\infty$, say $c_t\precsim c_t'$ (or $c_t'\succsim c_t$) as $t\to\infty$ if $c_t/c_t'\to0$ as $t\to\infty$. The aforementioned asymptotic results concerning $t$-design sets are then communicated by Proposition \ref{pro:CPnasymp}:

\begin{proposition}[The two-point homogeneous cases of Theorem 2.2 of Etayo, Marzo and Ortega-Cerd\`a \cite{Etayo...18}, Theorem 3.2 of Breger, Ehler, and Gr\"af \cite{Breger...18}]\label{pro:CPnasymp}
For $M$ any two-point homogeneous space of dimension $d$, there exists a sequence $(X_t)_{t=1}^\infty$ of $t$-design sets on $M$ of asymptotically optimal size $|X_t|\asymp t^{d}$, and such a sequence will satisfy $\rho_{X_t}
\asymp1/t$
as $t\to\infty$.
\end{proposition}

Note that the results communicated by Proposition \ref{pro:CPnasymp}, as stated in their original texts, are considerably more general than the case we present here, applying to broad classes of manifolds. Also note that the result \cite[Theorem 3.2]{Breger...18} of Breger, Ehler, and Gr\"af which provides the latter half of Proposition \ref{pro:CPnasymp} concerns sequences $(X_\lambda)_{\lambda=1}^\infty$ of $H_\lambda$-design sets of size $|X_\lambda|\asymp t^{2n}$. Table \ref{tab:PH} allows us to convert this statement to the form shown in Proposition \ref{pro:CPnasymp}.

We also recall the result \cite[Theorem 1.2]{EhlerGrochenig23} of Ehler and Gr\"ochenig that there exists an asymptotically optimal sequence of $t$-design curves on $S^2$:

\begin{theorem}[Theorem 1.2 of Ehler and Gr\"{o}chenig \cite{EhlerGrochenig23}]\label{thm:EG2}
There exists a constant $\mathscr C_{S^2}>0$ such that for any $t\in\Bbb N_+$, there exists a $t$-design curve on $S^2$ of length at most $\mathscr C_{S^2}t$.
\end{theorem}

We also recall the result \cite[Theorem 1.2]{Lindblad24} of the present author that there exist (simple) $t$-design curves of asymptotically optimal length on $S^3$:

\begin{theorem}[Theorem 1.2 of work \cite{Lindblad24} of the present author]\label{thm:lindbladexists}
There exists a constant $\mathscr C_{S^3}>0$ such that for any $t\in\Bbb N_+$ and $L>\mathscr C_{S^3}t^2$, there exists a simple $t$-design curve on $S^3$ of length $L$.
\end{theorem}

In fact, this Theorem \ref{thm:EG2} itself was already the result of one application of the $M=S^2$ case of the ``stitching'' construction communicated by Theorem \ref{thm:caps} (which was formalized, alongside all other spherical cases of this construction, by Ehler and Gr\"ochenig \cite[Sections 4-6]{EhlerGrochenig23}). Theorem \ref{thm:lindbladexists} then resulted from one application of the $n=1$ case of the ``lifting'' construction communicated by Theorem \ref{thm:cpntheorem} (which was formalized in past work \cite[Theorem 1.3]{Lindblad24} of the present author, where here we note $\Bbb{CP}^1\cong S^2$).
Our proof of Theorem \ref{thm:maintheorem} inductively applies these constructions to produce the desired result. 
In this inductive process, we desire to keep track of the covering radii of produced curves; to this end (and to the end of observing that Theorem \ref{thm:maintheorem}) has effectively been fully proven when $d=2$), we note that the following is a straightforward corollary of the approach \cite[Proof of Theorem 1.2]{EhlerGrochenig23} of Ehler and Gr\"ochenig:

\begin{corollary}[Corollary of Theorem 1.2 of Ehler and Gr\"{o}chenig \cite{EhlerGrochenig23}]\label{cor:EGcor}
There exists constants $\mathscr C_{S^2},\mathscr R_{S^2}>0$ such that for any $t\in\Bbb N_+$ and $L>\mathscr C_{S^2}t$, there exists a $t$-design curve on $S^2$ with finitely many self-intersections of length $L$ whose covering radius is at most $\mathscr R_{S^2}/t$.
\end{corollary}

Then, observing \eqref{eq:gencovradbound}, the following is also a straightforward corollary of the approach \cite[Proof of Theorem 1.3]{Lindblad24} of the present author:

\begin{corollary}[Corollary of Theorem 1.3 of the present author \cite{Lindblad24}]\label{cor:Lind}
There exists constants $\mathscr C_{S^3},\mathscr R_{S^3}>0$ such that for any $t\in\Bbb N_+$ and $L>\mathscr C_{S^3}t^2$, there exists a simple $t$-design curve on $S^3$ of length $L$ whose covering radius is at most $\mathscr R_{S^3}/t$.
\end{corollary}

As mentioned before, this $\gamma$ arises from applying the case of Theorem \ref{thm:cpntheorem} formalized in past work \cite[Theorem 1.3]{Lindblad24} of the author to one of the (unweighted) $\lfloor t/2\rfloor$-design curves $\beta$ on $S^2$ whose existence is guaranteed in Corollary \ref{cor:EGcor}.

\subsection{Lifting and stitching}
\label{sub:asympproof}

Having introduced the results we appeal to to prove Theorem \ref{thm:maintheorem}, we are now ready to execute the proof.

\begin{proof}[Proof of Theorem \ref{thm:maintheorem}]
Corollaries \ref{cor:EGcor} and \ref{cor:Lind} verify the theorem when $M$ is $S^2$ or $S^3$, and we note the corresponding results for $\Bbb{RP}^2$ and $\Bbb{RP}^3$ follow similarly. Therefore, we may begin assuming $M$ has dimension at least 4.
We first apply a slight modification of the construction of Theorem \ref{thm:caps} when $M\cong\Bbb{CP}^2$ to the $t$-design curves discussed in Corollary \ref{cor:Lind} (where, in the process, we appeal to certain freedoms we have to modify the curves of interest in Corollary \ref{cor:Lind} which arise from the understanding that they were produced by Theorem \ref{thm:constthm}) to prove Theorem \ref{thm:maintheorem} when $M\cong\Bbb{CP}^2$. We then inductively apply Theorems \ref{thm:cpntheorem} and \ref{thm:caps} (with Remark \ref{rmk:composition} in mind) to prove Theorem \ref{thm:maintheorem} whenever $M$ is any complex projective space or odd-dimensional sphere. Following this, we apply Theorem \ref{thm:RPcpntheorem} to prove the theorem for $M$ any real projective space, and then conclude by applying Theorem \ref{thm:caps} to prove the theorem for $M$ any other two-point homogeneous space.

We note that we could construct weighted design curves on $\Bbb{CP}^n$ directly from Theorem \ref{thm:caps} and Corollary \ref{cor:Lind} without any modifications (in the way we will build unweighted design curves on all other complex projective spaces), and that doing so would not cause any issues for our inductive construction because Theorem \ref{thm:cpntheorem} is capable of efficiently producing unweighted design curves from weighted design curves, but we execute this more pedantic argument for completeness. 

To begin, we consider $\mathscr C_{S^3}$ and $\mathscr R_{S^3}$ as in Corollary \ref{cor:Lind}, so for any $t\in\Bbb N_+$ and $L>\mathscr C_{S^3}t^2$, there exists a simple $2t$-design curve $\gamma_{2t,L}$ on $S^3$ of length $L$ saitsfying $\rho_{2t,L}\leq\mathscr R_{S^3}/t$. The curves $\gamma_{2t,L}$ all arise from the construction of Theorem \ref{thm:constthm}. Potentially increasing $\mathscr C_{S^3}$, from the detials of this construction (specifically, the details concerning the construction of $b$), we can guarantee that these curves satisfy a strong non-rigidity property: specifically, for any 1-submanifold $\Gamma\subset S^3$, we can construct a $2t$-design curve $\gamma_{2t,L,\Gamma}$ as in the theorem of length $L$ whose image has only finitely many intersections with $\Gamma$. We guarantee that it will still be the case that $\rho_{2t,L,\Gamma}\leq\mathscr R_{S^3}/t$. We notably perform this procedure without changing the speed of the curve.

We then apply Proposition \ref{pro:CPnasymp} to give existence of constants $C_{\Bbb{CP}^2},R_{\Bbb{CP}^2}>0$ and a sequence $(X_t)_{t=1}^\infty$ of $t$-design sets on $\Bbb{CP}^2$ such that $|X_t|\leq C_{\Bbb{CP}^2}t^{4}$ and $\rho_{X_t}\leq R_{\Bbb{CP}^2}/t$. Potentially increasing $C_{\Bbb{CP}^2}$ and $R_{\Bbb{CP}^2}$, we may remove finitely many entries of $(X_t)_{t=1}^\infty$ to guarantee that 
$\rho_{X_t}<\pi/8$
for all $t\in\Bbb N_+$. Then, we will have
\[\inf_{t\in\Bbb N_+}\left(\operatorname{arcsec}\sqrt{2\cot^2\rho_{X_t}-1}\right)>0,\]
so potentially increasing $\mathscr C_{S^{3}}$ again, we may guarantee that $\gamma_{2t,L}$ satisfies
\[\rho_{\gamma_{2t,L}}\leq\min\left(\frac\pi3,\operatorname{arcsec}\sqrt{2\cot^2\rho_{X_t}-1}\right)\]
for all $t\in\Bbb N_+$ and $L\geq\mathscr C_{S^{3}}t^{2}$. For each $t\in\Bbb N_+$, we then apply Theorem \ref{thm:caps} (the ``stitching'' construction) and Remarks \ref{rmk:composition} and \ref{rmk:differentalphas} with $M=\Bbb{CP}^2$ (so, $d=4$), $X=X_t$, each $\alpha_x$ one of the curves $\gamma_{2t,L,\Gamma_x}$ (where $\Gamma_x$ is inductively chosen to guarantee that our end curve has finitely many self-intersections), and $\rho:=2\rho_{X_t}$ for each $t\in\Bbb N_+$ to produce an (unweighted) $t$-design curve $\widetilde\gamma_{2t,L}:=\gamma_{X,\alpha,\rho}$ on $\Bbb{CP}^2$
which has finitely many self-intersections, whose covering radius satisfies
\begin{equation*}\label{eq:asympcovradCP2}
\rho_{\widetilde\gamma_{2t,L}}\leq\rho_t:=2\rho_{X_t}
\end{equation*}
and whose length satisfies
\begin{equation*}\label{eq:lengthCP2}
|X_t|L\cos\rho_t\sin\rho_t\leq\ell(\widetilde\gamma_{2t,L})\leq |X_t|L\sin\rho_t.
\end{equation*}
Writing $\mathscr R_{\Bbb{CP}^2}:=2 R_{\Bbb{CP}^2}$, we then clearly have $\rho_{\widetilde\gamma_{2t},L}\leq\mathscr R_{\Bbb{CP}^2}/t$. Then, using that $|\sin(x)|\leq|x|$, we have
\[\ell(\widetilde\gamma_{2t,L})\leq |X_t|L\sin\rho_t\leq C_{\Bbb{CP}^2}L\mathscr R_{\Bbb{CP}^2}t^{2n-1}.\]
Setting 
\[\mathscr C_{\Bbb{CP}^2}:=C_{\Bbb{CP}^2}\mathscr C_{S^{3}}\mathscr R_{\Bbb{CP}^2},\]
for any 
\[\widetilde L>\mathscr C_{\Bbb{CP}^2}t^{5}=C_{\Bbb{CP}^2}\mathscr C_{S^3}\mathscr R_{\Bbb{CP}^2}t^{4+2-1},\]
we may pick some $L\geq \widetilde L$ such that $\ell(\widetilde\gamma_{2t,L})=\widetilde L$. Writing
$\beta_{t,\widetilde L}:=\widetilde\gamma_{2t,L}$,
we then see that for any $t\in\Bbb N_+$ and $L>\mathscr C_{\Bbb{CP}^2}t^{5}$, there exists a $t$-design curve $\beta_{t,L}$ on $\Bbb{CP}^2$ of length $L$ with finitely many self-intersections whose covering radius satisfies $\rho_{\beta_{t,L}}\leq\mathscr R_{\Bbb{CP}^2}/t$. 

We take this result as our base case for induction. Setting 
\[m_n:=\lfloor n/2\rfloor(\lfloor n/2\rfloor-1)+n-1,\]
we observe that $m_{2n}=5$. Fixing $n\geq3$, we then assume that there exist constants $\mathscr C_{\Bbb{CP}^n},\mathscr R_{\Bbb{CP}^n}>0$ such that for any $t\in\Bbb N_+$ and $L>\mathscr C_{\Bbb{CP}^n}t^{m_{2n}}$, there exists a $t$-design curve $\beta_{t,L}$ on $\Bbb{CP}^n$ of length $L$ whose covering radius satisfies $\rho_{\beta_{t,L}}\leq\mathscr R_{\Bbb{CP}^n}/t$. Applying Theorem \ref{thm:cpntheorem} and Remark \ref{rmk:cpnunweighted} with 
\begin{equation}\label{eq:betacchoice}
\beta=\beta_{\lfloor t/2\rfloor,L},\quad c=\sqrt{L^2+\pi^2},
\end{equation}
we produce a simple $t$-design curve $\widetilde\beta_{\lfloor t/2\rfloor,L}:=\gamma_{\beta,c}$ on $S^{2n+1}$ of length
\[(t+1)\sqrt{L^2+\pi^2}\]
for $t\geq2$. 
Therefore, setting 
\[\mathscr C_{S^{2n+1}}:=\frac32\sqrt{\frac{\mathscr C^2_{\Bbb{CP}^n}}{4^{m_{2n}}}+\pi^2},\]
we may pick some $L\geq\widetilde L$ such that $\ell(\widetilde\beta_{\lfloor t/2\rfloor},L)=\widetilde L$ for any 
\[\widetilde L>\mathscr C_{S^{2n+1}}t^{m_{2n+1}},\]
as we have
\begin{equation*}
\mathscr C_{S^{2n+1}}t^{m_{2n+1}}\geq \frac32t^{m_{2n}+1}\sqrt{\frac{\mathscr C^2_{\Bbb{CP}^n}}{4^{m_{2n}}}+\frac{\pi^2}{t^{2m_{2n}}}}\geq(t+1)\sqrt{\mathscr C^2_{\Bbb{CP}^n}\lfloor t/2\rfloor^{2m_{2n}}+\pi^2}.
\end{equation*}
Moreover, from \eqref{eq:gencovradbound} (where we note $\rho_\alpha=\rho_{\beta_{t,L}}$ and $\Phi=k=1$), we have
\[\rho_{\widetilde\beta_{t,L}}\leq\sqrt{\frac{\mathscr R_{\Bbb{CP}^n}^2}{\lfloor t/2\rfloor^2}+\frac{\pi^2}{(t+1)^2}}\leq\sqrt{9\mathscr R_{\Bbb{CP}^n}+\pi^2}/t\leq\mathscr R_{S^{2n+1}}/t\]
for all $t\geq2$, where we set
\[\mathscr R_{S^{2n+1}}:=\sqrt{9\mathscr R_{\Bbb{CP}^n}^2+\pi^2}.\]
Thus, writing 
$\gamma_{t,\widetilde L}:=\widetilde\beta_{\lfloor t/2\rfloor,L}$
for $t\geq2$ (and noting that the $t=1$ case is trivial), we can then see that for any $t\in\Bbb N_+$ and $L>\mathscr C_{S^{2n+1}}t^{m_{2n+1}}$, there exists a simple $t$-design curve $\gamma_{t,L}$ on $S^{2n+1}$ of length $L$ whose covering radius satisfies $\rho_{\gamma_{t,L}}\leq\mathscr R_{\Bbb{CP}^n}/t$, and which arises from applying Theorem \ref{thm:cpntheorem} to an unweighted design curve. 

We now prepare to apply Theorem \ref{thm:caps}, which we do in a manner similar to how we treated the $M=\Bbb{CP}^2$ case. To this end, we apply Proposition \ref{pro:CPnasymp} to give existence of constants $C_{\Bbb{CP}^{n+1}},R_{\Bbb{CP}^{n+1}}>0$ and a sequence $(X_t)_{t=1}^\infty$ of $t$-design sets on $\Bbb{CP}^{n+1}$ such that $|X_t|\leq C_{\Bbb{CP}^{n+1}}t^{2(n+1)}$ and $\rho_{X_t}\leq R_{\Bbb{CP}^{n+1}}/t$. Potentially increasing $C_{\Bbb{CP}^{n+1}}$ and $R_{\Bbb{CP}^{n+1}}$, we may remove finitely many entries of $(X_t)_{t=1}^\infty$ to guarantee that $\rho_{X_t}<\pi/8$ for all $t\in\Bbb N_+$. Then, we will have
\[\inf_{t\in\Bbb N_+}\left(\operatorname{arcsec}\sqrt{2\cot^2\rho_{X_t}-1}\right)>0,\]
so potentially increasing $\mathscr C_{S^{2n+1}}$, we may guarantee that $\gamma_{2t,L}$ satisfies
\[\rho_{\gamma_{2t,L}}\leq\min\left(\frac\pi3,\operatorname{arcsec}\sqrt{2\cot^2\rho_{X_t}-1}\right)\]
for all $t\in\Bbb N_+$ and $L\geq\mathscr C_{S^{2n+1}}t^{2}$. For each $t\in\Bbb N_+$, we then apply Theorem \ref{thm:caps} (the ``stitching'' construction) and Remark \ref{rmk:composition} with $M=\Bbb{CP}^{n+1}$ (so, $d=4$), $X=X_t$, $\alpha=\gamma_{2t,L}$, and $\rho:=2\rho_{X_t}$ for each $t\in\Bbb N_+$ to produce an (unweighted) $t$-design curve $\widetilde\gamma_{2t,L}:=\gamma_{X,\alpha,\rho}$ on $\Bbb{CP}^{n+1}$
which has finitely many self-intersections, whose covering radius satisfies
\begin{equation*}\label{eq:asympcovradCP2}
\rho_{\widetilde\gamma_{2t,L}}\leq\rho_t:=2\rho_{X_t}
\end{equation*}
and whose length satisfies
\begin{equation*}\label{eq:lengthCP2}
|X_t|L\cos\rho_t\sin\rho_t\leq\ell(\widetilde\gamma_{2t,L})\leq |X_t|L\sin\rho_t.
\end{equation*}
Writing $\mathscr R_{\Bbb{CP}^{n+1}}:=2 R_{\Bbb{CP}^{n+1}}$, we then clearly have $\rho_{\widetilde\gamma_{2t},L}\leq\mathscr R_{\Bbb{CP}^{n+1}}/t$. Then, using that $|\sin(x)|\leq|x|$, we have
\[\ell(\widetilde\gamma_{2t,L})\leq |X_t|L\sin\rho_t\leq C_{\Bbb{CP}^{n+1}}L\mathscr R_{\Bbb{CP}^{n+1}}t^{2n-1}.\]
Setting 
\[\mathscr C_{\Bbb{CP}^{n+1}}:=C_{\Bbb{CP}^{n+1}}\mathscr C_{S^{2n+1}}\mathscr R_{\Bbb{CP}^{n+1}},\]
for any 
\[\widetilde L>\mathscr C_{\Bbb{CP}^{n+1}}t^{m_{2(n+1)}}=C_{\Bbb{CP}^{n+1}}\mathscr C_{S^{2n+1}}\mathscr R_{\Bbb{CP}^{n+1}}t^{m_{2(n+1)+m_{2n+1}-1}},\]
we may pick some $L\geq \widetilde L$ such that $\ell(\widetilde\gamma_{2t,L})=\widetilde L$. Writing
$\widetilde\beta_{t,\widetilde L}:=\widetilde\gamma_{2t,L}$,
we then see that for any $t\in\Bbb N_+$ and $L>\mathscr C_{\Bbb{CP}^{n+1}}t^{m_{2(n+1)}}$, there exists a $t$-design curve $\widetilde\beta_{t,L}$ on $\Bbb{CP}^{n+1}$ of length $L$ with finitely many self-intersections whose covering radius satisfies $\rho_{\widetilde\beta_{t,L}}\leq\mathscr R_{\Bbb{CP}^{n+1}}/t$. Thus, by induction, we have proved the theorem when $M$ is a complex projective space or odd-dimensional sphere.

Now, set $\mathscr C_{\Bbb{RP}^{2n+1}}:=\mathscr C_{S^{2n+1}}$.
If we had instead applied Theorem \ref{thm:RPcpntheorem} and the natural analogue of Remark \ref{rmk:cpnunweighted} with $\beta$ and $c$ as in \eqref{eq:betacchoice} (or applied them to the curves of interest in Corollary \ref{cor:EGcor} when $n=1$), the exact same arguments would give that for any $t\in\Bbb N_+$ and 
\[L>\mathscr C_{S^{2n+1}}t^{m_{2n+1}}\geq\mathscr C_{\Bbb{RP}^{2n+1}}\lfloor t/2\rfloor^{m_{2n+1}},\] 
there exists a simple $\lfloor t/2\rfloor$-design curve on $\Bbb{RP}^{2n+1}$ of length $L$. This completes the proof of Theorem \ref{thm:maintheorem} when $M$ is an odd-dimensional real projective space, completing the proof of the theorem whenever $M$ has odd dimension.

We may now proceed assuming $M$ is a two-point homogeneous space of some even dimension $d$. To this end, we will apply the setting of Theorem \ref{thm:maintheorem} concerning odd-dimensional spheres we have just verified alongside Proposition \ref{pro:CPnasymp} and Theorem \ref{thm:caps}. We consider the $t$-design curves $\gamma_{t,L}$ we built on $S^{d-1}$ in the arguments above. We then apply Proposition \ref{pro:CPnasymp} to give existence of constants $C_M,R_M>0$ and a sequence $(X_t)_{t=1}^\infty$ of $t$-design sets such that $|X_t|\leq C_{M}t^{2n}$ and $\rho_{X_t}\leq R_{M}/t$. As in the $M=\Bbb{CP}^n$ setting considered above, potentially increasing $C_{\Bbb{CP}^n}$, $R_{\Bbb{CP}^n}$, and $\mathscr C_{S^{2n-1}}$, we may guarantee that 
\[\rho_{X_t}<\frac\pi8,\quad \rho_{\gamma_{2t,L}}\leq\min\left(\frac\pi3,\operatorname{arcsec}\sqrt{2\cot^2\rho_{X_t}-1}\right)\]
for all $t\in\Bbb N_+$ and $L\geq\mathscr C_{S^{2n-1}}t^{m_{2n-1}}$. 
We may then apply Theorem \ref{thm:caps} (the ``stitching'' construction) with $X=X_t$ and $\alpha=\gamma_{2t,L}$ for each $t\in\Bbb N_+$ to produce an weighted $t$-design curve 
\[(\widetilde\gamma_{2t,L},w_{t,L}):=(\gamma_{X,\alpha,\rho},w_{X,\alpha,\rho})\] 
on $M$
which has finitely many self-intersections, whose weight function is certainly bounded away from 0 and $\infty$, whose covering radius satisfies
\begin{equation*}\label{eq:asympcovrad2}
\rho_{\widetilde\gamma_{2t,L}}\leq\rho_t:=2\rho_{X_t}
\end{equation*}
whose length satisfies
\[\ell(\widetilde\gamma_{2t,L})\leq |X_t|L\sin\rho_t.\]
Selecting $\mathscr C_M$ exactly as in the $M=\Bbb{CP}^{n+1}$ setting, we see that for any
\[\widetilde L>\mathscr C_Mt^{m_d},\]
we may pick some $L\geq\widetilde L$ such that $\ell(\widetilde\gamma_{2t,L})=\widetilde L$. Writing $\widetilde\beta_{t,\widetilde L}:=\widetilde\gamma_{2t,L}$ and $\widetilde w_{t,\widetilde L}:=w_{t,L}$,
we then see that for any $t\in\Bbb N_+$ and $L>\mathscr C_{M}t^{m_{d}}$, there exists a weighted $t$-design curve $(\widetilde\beta_{t,L},\widetilde w_{t,L})$ on $M$ of length $L$ with finitely many self-intersections whose weight function is bounded away from 0 and $\infty$. This conclusion completes the proof altogether.
\end{proof}

\section*{Acknowledgements}
\label{sec:thanks}

The author would like to acknowledge Henry Cohn for taking part in helpful conversations about problems related to that which this manuscript addresses. The author would also like to thank the School of Science, the Department of Mathematics, and the Office of Graduate Education for support through the MIT Dean of Science fellowship during their doctoral studies, as well as NSF grant DMS-2105512 and the Simons Foundation Award \#994330 (Simons Collaboration on New Structures in Low-Dimensional Topology).

\section*{Artificial intelligence}
\label{sec:AI}

We note that artificial intelligence (AI) systems were not used to develop the research program communicated by this work (which broadly predates the wide-scale implementation of these systems in mathematics), or to write this manuscript. An LLM was used to review surrounding literature and to check for errors in the text.

\bibliography{Curvesbib.bib}

\end{document}